\documentclass[11pt, letterpaper]{amsart}
\usepackage[mathscr]{eucal}
\usepackage{palatino, mathpazo, amsfonts, mathrsfs, amscd}
\usepackage{url}
\usepackage{amssymb, amsmath, amsthm}
\usepackage{soul}
\usepackage{stackrel}
\usepackage{bm}
\usepackage{stmaryrd}
\usepackage{tikz-cd}
\usepackage{tikz}
\usetikzlibrary{arrows}
\usepackage{enumitem}

\newtheorem{theorem}{Theorem}[section]
\newtheorem{lemma}[theorem]{Lemma}

\newtheorem{proposition}[theorem]{Proposition}
\newtheorem{corollary}[theorem]{Corollary}

\theoremstyle{remark}
\newtheorem{remark}[theorem]{Remark}
\newtheorem{example}[theorem]{Example}
\newtheorem{definition}[theorem]{Definition}
\newtheorem{assumption}[theorem]{Assumption}

\numberwithin{equation}{section}
\usepackage{todonotes}

\newcommand{\spec}{\operatorname{Spec}}

\newcommand{\wt}{\widetilde}

\newcommand{\cc}[1]{\mathcal{#1}}  

\newcommand{\af}{\mathbb{A}}
\newcommand{\CC}{\mathbb{C}}
\newcommand{\ZZ}{\mathbb{Z}}

\newcommand{\QQ}{\mathbb{Q}}

\newcommand{\RR}{\mathbf{R}}

\DeclareMathOperator{\ch}{ch}

\DeclareMathOperator{\rk}{rk}

\DeclareMathOperator{\Hom}{Hom}

\newcommand{\br}[1]{\left\langle#1\right\rangle}  

\newcommand{\op}[1]{\operatorname{#1}}

\usepackage{hyperref}

\title[matrix factorizations and HRR]{A localized Chern character for matrix factorizations and Hirzebruch--Riemann--Roch}

\author[Shoemaker]{Mark Shoemaker}
\address{
 \begin{tabular}{l}
	   Mark Shoemaker \\
  \hspace{.1in} Colorado State University \\
     \hspace{.1in} Department of Mathematics \\
  \hspace{.1in} 1874 Campus Delivery  \\
  \hspace{.1in} Fort Collins, CO, USA, 80523-1874\\
  \hspace{.1in} Email: {\bf mark.shoemaker@colostate.edu} \\
 \end{tabular}
}

\begin{document}

\begin{abstract}
   Let $Y$ be a smooth quasi-projective complex variety with \\$w \colon Y \to \mathbb{C}$ a regular function.  In recent work, we constructed a Chern character from the Grothendieck group of the category of matrix factorizations of $w$ to the critical cohomology of $w$.  In this paper we prove a Hirzebruch--Riemann--Roch formula for matrix factorizations with respect to this Chern character.  For matrix factorizations $\mathcal E$ and $\mathcal F$, we compute the virtual rank of the derived Hom complex $ \mathbf{R} \text{Hom}_{\text{Fact}(Y, w)}(\mathcal{E}, \mathcal{F})$ in terms of the Chern characters of $\mathcal E^\vee$ and $\mathcal F$.
\end{abstract}

\maketitle
\tableofcontents
\setcounter{section}{-1}
\section{Introduction}

Let $X$ be a smooth projective complex variety and $\cc E$ a coherent sheaf on $X$.  The Euler characteristic of $\cc E$ is defined to be
\begin{equation}
    \chi(X, \cc E) := \sum_{i \geq 0} (-1)^i \dim H^i(X, \cc E).
\end{equation}
By definition it is an algebraic invariant of $\cc E,$ but the Hirzebruch--Riemann--Roch  theorem establishes that this quantity is in fact topological,
via the equation
$$\chi(X, \cc E) = \int_X \op{Td}_X \ch(\cc E).$$

The goal of this paper is to prove a similar statement in the context of Landau--Ginzburg models and matrix factorizations.   
Let $Y$ be a smooth complex quasi-projective variety
with $w \colon Y \to \CC$ a regular function not equal to zero.  The pair $(Y, w)$ is called a \emph{Landau--Ginzburg} (LG) model.  Landau--Ginzburg models arise in many contexts, for instance as the mirrors to Fano manifolds \cite{G2, HV}, and as examples of noncommutative crepant resolutions \cite{ Sha, Asp}.  Let $Z = \op{Crit}(w) = \{dw=0\}.$  An LG model is called \emph{smooth} if $Z$ is proper over $\CC$.

Associated to $(Y, w)$ is the derived category of matrix factorizations, $\op{MF}(Y, w)$, whose objects consist of a pair of vector bundles $E_0, E_1$, together with maps $\phi_0\colon E_0 \to E_{1}$ and $\phi_{1}\colon E_{1} \to E_0$ such that 
\begin{equation}
\phi_0 \circ \phi_{1} = w\cdot \op{id}_{E_1}, \hspace{1 cm}
\phi_{1}  \circ \phi_0 = w\cdot \op{id}_{E_{0}}.
\end{equation}

In \cite{ShoeTopChern}, we construct a Chern character 
$$\ch_{(Y, w)}\colon K_0(\op{MF}(Y, w)) \to \cc H(Y, w)$$ mapping from the Grothendieck group of the category of matrix factorizations of $w$ to the 
critical cohomology of $w$, where the latter is defined as 
\begin{equation}\label{e: critcoh0}\cc H(Y, w) := \varinjlim_{U\supset Z} H^*(U, U_{<0}),\end{equation}
with $U_{<0} := \op{Re}(w)^{-1}(-\infty, 0) \cap U.$
The main result of \cite{ShoeTopChern} is a Grothendieck--Riemann--Roch theorem for  proper morphisms of LG models with respect to $\ch_{(Y, w)}$. 

Let  $(Y, w)$ be a smooth LG model.  Assume further that $Z = \op{Crit}(w) \subset X = w^{-1}(0).$
Given matrix factorizations $\cc E, \cc F \in \op{Ob}\op{MF}(Y, w),$ define
    \begin{align*}
        \chi^{\ZZ/2}
    \left(\cc E, \cc F\right) 
    & := 
    \dim H^0\RR \op{Hom}_{\op{Fact}(Y, w)}(\cc E, \cc F) - \dim H^1 \RR \op{Hom}_{\op{Fact}(Y, w)}(\cc E, \cc F). \nonumber
    \end{align*}
In this paper we show that $\chi^{\ZZ/2}
    \left(\cc E, \cc F\right)$ is also a topological quantity, depending only on the Chern characters of $\cc E^\vee$ and $\cc F$. 

\subsection{Results and strategy}

Our main result, Corollary~\ref{c:HRR2}, is the following equality:
\begin{equation}
     \chi^{\ZZ/2}(\cc E, \cc F) = \int_Y \op{Td}_Y \ch_{(Y, -w)}(\cc E^\vee) \wt \cup \ch_{(Y, w)}(\cc F).
\end{equation}
The idea of the proof is to show the commutativity of the following diagram
\begin{equation}\label{e:bigdiagram0}
    \begin{tikzcd}[column sep=large]
      K_0(\op{MF}(Y, -w)) \otimes  K_0(\op{MF}(Y, w)) \ar[d, "\ch_{(Y, -w)} \otimes \ch_{(Y, w)}"] \ar[r, "-\otimes -"] & K_0(\op{MF}_Z(Y, 0)) \ar[d, swap]\ar[r, "\RR^0p_* - \RR^1p_*"]  & 
    K_0^{\op{alg}}(pt)  
    \ar[d, "\rk"]
    \\
    \cc H(Y, -w) \otimes \cc H(Y, w) \ar[r, " - \wt \cup - "] & H^*(Y, Y\setminus Z) \ar[r, "\int_Y (\op{Td}_Y \cup - )"] &  \QQ,
    \end{tikzcd}
\end{equation}
where the middle vertical arrow and bottom left horizontal arrow are described below.  

Objects of $\op{MF}_Z(Y, 0)$ are  two-periodic complexes, and the middle vertical arrow is a two-periodic version of the localized Chern character.  Commutativity of the right square gives a Hirzebruch--Riemann--Roch theorem for two-periodic complexes.  This is the content of Section~\ref{s:tp}.

The commutativity of the left square may be viewed as a multiplicativity statement for the Chern character $\ch_{(Y, w)}$.  The challenge here is that the naive cup product of a class in $\cc H(Y, -w)$ with a class in $\cc H(Y, w)$ does not yield an element of $H^*(Y, Y\setminus Z)$.  More precisely, for $U$ an open neighborhood of $Z$, the union $U_{>0} \cup U_{<0}$ is given by $U \setminus w^{-1}(0).$  In particular, for $\hat \theta \in H^*(U, U_{>0})$ and $\hat \phi \in H^*(U, U_{<0})$ representing classes $\theta \in \cc H(Y, -w)$ and $\phi \in \cc H(Y, w)$,
the cup product $\hat \theta \cup \hat \phi$ need not have compact support.

To resolve this, we define a  \emph{refined cup product}
\begin{equation}\label{e:refcup0} -\wt \cup -\colon \cc H(Y, -w)\otimes \cc H(Y, w) \to H^*(Y, Y\setminus Z).\end{equation}
Choose a Hermitian metric on $Y$ compatible with the complex structure, and consider the flow along $\nabla \op{Re}(w)$.  We may use this flow to deform the support of either of the two classes $\hat \theta$ or $\hat \phi$.  Let $\Psi_t$ denote the flow along $\nabla \op{Re}(w)$ for time $t$.  We prove that for $\hat \theta \in H^*(U, U_{>0})$ and $\hat \phi \in H^*(U, U_{<0})$, the class 
$\hat \theta \cup \Psi_{-1}^*(\hat \phi)$
is supported on $Z$ and yields, via excision, the desired class in $H^*(Y, Y\setminus Z)$.  See Section~\ref{ss:pairing} for details. 

\subsection{Topological $K$-theory and a localized Chern character}

In \cite{BFMKtheory}, Baum--Fulton--MacPherson demonstrate that the Grothendieck--Riemann--Roch theorem may be naturally understood as a passage from algebraic to topological $K$-theory.  They construct, for $Z$ a complex variety, a homomorphism 
$$\alpha_*\colon K_0^{\op{alg}}(Z) \to K_0^{\op{top}}(Z),$$ and prove it is covariant for proper maps.

Following this perspective, in \cite{ShoeTopChern} we define a homomorphism
$$\alpha_{(Y, w)}\colon K_0(\op{MF}(Y, w)) \to \cc K^0(Y, w),$$
where $\cc K^0(Y, w)$ is the critical topological $K$-theory of the LG model $(Y, w)$, defined in analogy to \eqref{e: critcoh0} as $\varinjlim_{U\supset Z} K^0_{\op{top}}(U, U_{<0}).$
We prove that $\alpha_{(Y, w)}$ is covariant for proper LG maps and satisfies various other functorial properties.  

In this paper the proof also passes through topological $K$-theory.
We construct a \emph{localized} version of $\alpha_{(Y, w)}$.
 Define the localized critical $K$-theory of $w$ to be 
   $$ \cc K^0_{Z}(Y, w) :=\varinjlim_{U\supset Z} K^0_{\op{top}}\left(U,  U \setminus (w^{-1}(\mathbb{R}_{> 0}) \cup Z)\right).$$
For $\cc E = (E_0, E_1, \phi_0, \phi_1) \in K_0(\op{MF}(Y, w))$, choose Hermitian metrics on $E_0, E_1.$
Consider the 2-term complex
$$ E_1 \xrightarrow{\phi_1 - \phi_0^*} E_0,$$
where $\phi_0^*$ is the adjoint of $\phi_0$ with respect to the given metrics.  Define the map:
\begin{align}\label{e:local0}
 \alpha^{Z}_{(Y, w)}\colon   K_0(\op{MF}(Y, w)) & \to  \cc K^0_{Z}(Y, w)\\
 (E_0, E_1, \phi_0, \phi_1)&\mapsto [E_1 \xrightarrow{\phi_1 - \phi_0^*} E_0]. \nonumber
\end{align}
In Theorem~\ref{t:chloc}, we prove that $\alpha^{Z}_{(Y, w)}$
is well-defined, and agrees with $\alpha_{(Y, w)}$ after composing with the restriction 
$\cc K^0_{Z}(Y, w) \to \cc K^0(Y, w).$

Given $G_\bullet \in \cc K^0_{Z}(Y, -w)$ and $ F_\bullet  \in \cc K^0_{Z}(Y, w)$, 
the product
$
 G_\bullet \otimes F_\bullet$
lies in $\varinjlim_{U\supset Z} K^0_{\op{top}}(U, U \setminus Z) = K^0_{\op{top}}(Y, Y\setminus Z).$  This may be identified with $K_0^{\op{top}}(Z)$ via the Thom--Gysin isomorphism
$h_{\op{top}}\colon K^0_{\op{top}}(Y, Y\setminus Z) \to K_0^{\op{top}}(Z).$

For matrix factorizations $\cc E, \cc F \in \op{Ob}\left(\op{MF}(Y, w)\right)$,
we prove the following identity (Theorem~\ref{t:HRR1}):
$$\chi^{\ZZ/2}(\cc E, \cc F) = \rk p_!h_{\op{top}}\left(\alpha_{(Y, -w)}^{Z}(\cc E^\vee) \otimes \alpha_{(Y, w)}^{Z}(\cc F)\right),$$
where $p_!\colon K^{\op{top}}_*(Z) \to K^{\op{top}}_*(pt)$.
We also compare the map \eqref{e:local0} to the refined cup product \eqref{e:refcup0}.
We prove (Corollary~\ref{c:defvsloc} and multiplicativity of $\ch_{\op{loc}}$) that 
$$\ch_{(Y, -w)}(\cc E^\vee) \wt \cup \ch_{(Y, w)}(\cc F) = \ch_{\op{loc}}\left( \alpha_{(Y, -w)}^{Z}(\cc E^\vee) \otimes \alpha_{(Y, w)}^{Z}(\cc F)\right)$$
in $H^*(Y, Y\setminus Z).$  The main theorem then follows from these identities
and the 
 singular Riemann--Roch theorem of Baum--Fulton--MacPherson \cite{BFM, BFMKtheory}.  

\subsection{Relation to other work}
There have been numerous Hirzebruch--Riemann--Roch type theorems for matrix factorizations in various categorical contexts.  In the equivariant affine case, a Chern character map to Hochschild homology $\op{HH}_*(\op{MF}(Y, w))$ was computed by Polishchuk--Vaintrob in \cite{PVChern} and a Hirzebruch--Riemann--Roch theorem was proved. In \cite{KiPo}
B. Kim--Polishchuk constructed  a  Chern character to $\op{HH}_*(\op{MF}(Y, w))$ by defining an analogue of the Atiyah class for matrix factorizations.  
B. Kim applied this construction to prove a Hirzebruch--Riemann--Roch theorem
for global matrix factorizations in \cite{KimHRR}.
This was later generalized to the stacky setting by Choa--Kim--Sreedhar in \cite{CKS}.  Using related ideas, a Hirzebruch--Riemann--Roch theorem for the periodic cyclic homology of the category of matrix factorizations
was proven by H. Kim--T. Kim in \cite{KimKim2023}.

A common feature of each of the above results is that they  make use of a \emph{categorical} Chern character landing in  Hochschild homology or periodic cyclic homology of $\op{MF}(Y, w)$. 
In contrast, this paper takes a  topological approach.
We show that
$\chi^{\ZZ/2}(\cc E, \cc F)$ depends only on the Chern characters $\ch_{(Y, -w)}(\cc E^\vee)$ and  $\ch_{(Y, w)}(\cc F)$ lying in the critical cohomology.  We also show that the computation factors through topological $K$-theory.  
The methods developed here will have further applications to the enumerative geometry of gauged linear sigma models and other LG models.  
Using the results in this paper and its precursor \cite{ShoeTopChern}, we will define an $A$-model integral structure for a Landau--Ginzburg model $(Y, w)$ arising from topological critical $K$-theory and investigate applications in future work.

\subsection{Statement on the use of AI}

    This paper was written between July and December of 2026 with the assistance of the basic subscription (about \$20 per month) versions of ChatGPT (from July to October) and Claude (from October to December).    

    The main argument is my own, as is all writing.  AI was helpful at key points both in pointing me towards standard techniques and results from areas outside of my  expertise, and in proving certain technical intermediate results (listed below) independently.  At points where AI was used for proofs I carefully checked all arguments and rewrote them according to my own understanding, simplifying and making corrections when necessary.

    The proof of Lemma~\ref{l:flow} was obtained by ChatGPT.  I used Claude to generate the flow visualization in Example~\ref{e:pic}.
    ChatGPT found an error in the original version of Proposition~\ref{p:iso2} and provided a corrected statement and proof.  
    My first proof of the main result only applied to $\ZZ$-graded matrix factorizations.  The $\ZZ/2$-graded version requires Proposition~\ref{p:commy}, which was proven by ChatGPT.  This proposition is independently interesting, as it allows one to generalize the  Riemann--Roch theorem of \cite{BFMKtheory} to the setting of two-periodic complexes.

    The final draft of the paper was checked by Claude, which found numerous small errors and typos.
\subsection{Acknowledgements}
I would like to thank Nicolas Addington, Michael Brown, David Favero,  Tyler Kelly, Ben Knudsen,
Jeongseok Oh, and Alexander Polishchuk for valuable discussions and correspondence related to this work.  
This work was partially 
supported by the Simons Foundation Travel Grant 958189.

\section{Review of Matrix Factorizations}

In this section we review the theory of matrix factorizations as developed by Orlov \cite{Orlov, OrlNA}, Positselski \cite{Pos1, Pos2}, Polishchuk--Vaintrob \cite{PVStacks}, Ballard--Favero--Katzarkov \cite{BFKKer}, and others.

    \subsection{The derived category of matrix factorizations}
Let $Y$ be a quasi-projective complex variety and $w \colon Y \to \CC$ a regular function.  
\begin{definition} If $Y$ is smooth, we call the pair $(Y, w)$ a \emph{Landau--Ginzburg (LG) model}.
\end{definition}

\begin{definition}\label{d:mf} Given $w\colon Y \to \CC$,
a \emph{matrix factorization of $w$} is the data $\cc E =  (E_{0}, E_1, \phi_{0}, \phi_1)$ where $E_i$ are 
locally free sheaves of finite type on $Y$
and $\phi_0\colon E_0 \to E_{1}$, $\phi_{1}\colon E_{1} \to E_0$,  are maps satisfying:
\begin{align*}
\phi_1 \circ \phi_{0} &= w\cdot\op{Id}_{E_0} \\
\phi_{0}  \circ \phi_1 &= w\cdot\op{Id}_{E_{1}}.
\end{align*}

\end{definition}

There is a shift operator $[1]$ defined by 
\[\cc E[1] = (E_1, E_0 , -\phi_1, -\phi_0).\]
Matrix factorizations form a $\ZZ/2$-graded dg category, denoted $\op{Fact}(Y, w)$, where
morphisms 
of degree $0$ are given by 
\[\Hom_{\op{Fact}(Y, w)}^{0}(\cc E, \cc F) := \Hom_{\op{Qcoh}(Y)}(E_0, F_0 ) \oplus \Hom_{\op{Qcoh}(Y)}(E_1, F_1 ),\]
and morphisms of degree $1$ are given by 
\[\Hom_{\op{Fact}(Y, w)}^{1}(\cc E, \cc F) := \Hom_{\op{Qcoh}(Y)}(E_0, F_1 ) \oplus \Hom_{\op{Qcoh}(Y)}(E_1, F_0).\]
For a morphism $p$ of degree $k$, the differential $D$ is given by
$$Dp = \phi^F \circ p - (-1)^k p \circ \phi^E.$$

Let $Z^0\op{Fact}(Y, w)$ denote the category whose objects are those of $\op{Fact}(Y, w)$ and whose morphisms are closed degree 0 morphisms of $\op{Fact}(Y, w)$.  Let $H^0\op{Fact}(Y, w)$ denote the category whose morphisms are equivalence classes of morphisms from $Z^0\op{Fact}(Y, w)$ modulo exact morphisms.  Define \\$\op{LHZ}(Y, w) \subset H^0\op{Fact}(Y, w)$ to be the full subcategory consisting of matrix factorizations that are locally contractible.  $\op{LHZ}(Y, w)$ is a thick triangulated subcategory of $H^0\op{Fact}(Y, w)$ \cite{PVStacks}.

Given a morphism $p\colon \cc E \to \cc F \in Z^0\op{Fact}(Y, w),$ define the cone of $p$ to be the factorization 
$$\cc C(p) = \left(C(p)_0, C(p)_1, \phi^C_0, \phi^C_1\right),$$
where 
$$C(p)_0 = F_0 \oplus E_1 ,\;\;\; C(p)_1 = F_1 \oplus E_0,$$
with 
$$\phi^C_0 = \left( \begin{array}{cc}\phi^F_0 & p_1 \\
0 & -\phi^E_1
\end{array}\right),\;\;\; \phi^C_1 = \left( \begin{array}{cc}\phi_1^F & p_0 \\
0 & -\phi_0^E
\end{array}\right).$$
Define a \emph{standard triangle} in $H^0\op{Fact}(Y, w)$ to be a triangle of the form
$$ \cc E \xrightarrow{p} \cc F \xrightarrow{q} \cc C(p) \xrightarrow{r} \cc E[1]$$
where $q$ and $r$ are the obvious morphisms.  An \emph{exact triangle} is one which is isomorphic to a standard triangle.  This makes $H^0\op{Fact}(Y, w)$ into a triangulated category \cite[Proposition~2.3]{OrlNA}.

\begin{definition}
    The \emph{derived category of matrix factorizations} of $(Y, w)$ is the triangulated category obtained as the Verdier quotient 
    $$\op{MF}(Y, w) := H^0\op{Fact}(Y, w)/ \op{LHZ}(Y, w).$$
\end{definition}

\begin{remark}\label{r:lfc}
    More generally, one may define a \emph{factorization of $w$} to be as in Definition~\ref{d:mf}, but with $E_0$ and $E_1$ now (quasi-)coherent sheaves on $Y$.  Let $\op{Fact}_{\op{coh}}(Y, w)$ denote the dg category of coherent factorizations.   Given a complex of coherent factorizations:
\[
\cc E^i \xrightarrow{d^i} \cc E^{i+1} \xrightarrow{d^{i+1}} \cdots \xrightarrow{d^{j-1}} \cc E^j,
\]
define the totalization of this complex to be the factorization $\cc T = (T_0, T_1, \phi^T_0, \phi^T_1)$ where 
$$T_0 = \bigoplus_{k+m \equiv 0 \mod 2} E_k^m ,\;\;\; T_1 = \bigoplus_{k+m \equiv 1 \mod 2} E_k^m,$$
with 
$$\phi^T_i|_{E_k^m} = d_k^m + (-1)^m \phi_k^{E^m}.$$  Let $\op{Acyc}(Y, w)$ be the thick subcategory of $H^0\op{Fact}_{\op{coh}}(Y, w)$ generated by the totalizations of bounded exact complexes from $Z^0\op{Fact}_{\op{coh}}(Y, w)$. 
  By \cite[Proposition~3.14]{BFKKer}, the associated derived category \\$H^0\op{Fact}_{\op{coh}}(Y, w)/ \op{Acyc}(Y, w)$ is equivalent to $\op{MF}(Y, w)$. 
\end{remark}

\begin{lemma}\label{l:fib exact}
    If a factorization $\cc E$ is locally contractible at $x \in X = w^{-1}(0)$,  it is exact when restricted to the fiber over $x.$
\end{lemma}

\begin{proof}
    Let $U \subset Y$ be an affine open set such that $\cc E|_U$ is contractible.
    Restrict further if necessary, so that $E_0$ and $E_1$ are free on $U$.  Let $r = \op{rank}(E_0) = \op{rank}(E_1)$. Then we may represent $\phi_0$ and $\phi_1$ as $r \times r$ matrices with entries in $\cc O_U$, satisfying
    $\phi_0  \phi_1 = \phi_1  \phi_0 = w \cdot\op{Id}.$  By the contractibility above, we also have matrices $h_0, h_1$ such that 
    \begin{align} \label{e:hom}
         h_0 \phi_1 + \phi_0 h_1 &=\op{Id}_{ E_1} \\
        h_1 \phi_0 + \phi_1 h_0 &=\op{Id}_{ E_0}. \nonumber
\end{align}
Let $x \in X$ be a closed point.  The homotopy \eqref{e:hom} restricts to the fiber, from which it follows that 
$\ker(\phi_1(x)) = \op{im}(\phi_0(x))$ and 
$\ker(\phi_0(x)) = \op{im}(\phi_1(x))$.
\end{proof}

\subsection{Categories of singularities}

Let $X$ be a quasi-projective scheme.  Let $\op{D}^b(X)$ denote the bounded derived category of coherent sheaves on $X$.  Let $\op{Perf}(X)$ denote the subcategory of perfect complexes.  \begin{definition}\cite{Orlov}
    The \emph{category of singularities of $X$} is the triangulated category obtained as the Verdier quotient 
    $$\op{D}_{\op{Sg}}(X) = \op{D}^b(X)/\op{Perf}(X).$$
\end{definition}

Let $(Y, w)$ be an LG model with $w$ not a zero divisor, and let $X = w^{-1}(0).$
Given a matrix factorization 
$\cc E = (E_0, E_1, \phi_0, \phi_1)$, let $E_\bullet$ denote the 2-term complex of vector bundles 
$$E_\bullet = E_1 \xrightarrow{\phi_1} E_0.$$
The cokernel $\op{Coker}\phi_1$ may be viewed as a sheaf on $X$.  A morphism $p\colon \cc E \to \cc F \in Z^0\op{Fact}(Y, w)$ induces a morphism 
$\op{Coker}\phi^E_1 \to \op{Coker}\phi^F_1$, and thus we obtain a functor
$$\op{Cok}\colon Z^0\op{Fact}(Y, w) \to \op{Coh}(X).$$  Orlov proved the following.
\begin{theorem}[\cite{Orlov, OrlNA}]\label{t:OrEq}  Assume that $w$ is not a zero divisor.
    Then the functor $\op{Cok}\colon Z^0\op{Fact}(Y, w) \to \op{Coh}(X)$ induces an equivalence of triangulated categories 
    $$\Sigma\colon \op{MF}(Y, w) \to \op{D}_{\op{Sg}}(X).$$
\end{theorem}

\subsection{Support}
\begin{definition}\label{d:support}
 Let $X = w^{-1}(0) \subset Y$  and let $S$ be a closed subvariety of $X$.  Following \cite[Section~5]{PVStacks}, define \emph{the homotopy category of matrix factorizations of $w$  supported on $S$} to be the full subcategory $H^0\op{Fact}_S(Y, w)$ of $H^0\op{Fact}(Y, w)$ consisting of factorizations $\cc E$ such that:
 $$H^*(\cc E, x) = 0 \text{ for all closed points } x \in X \setminus S,$$
 where $H^*(\cc E, x)$ denotes the cohomology at the fiber over $x$.
\end{definition}
Notice that $\op{LHZ}(Y, w)$ is a subcategory of  $H^0\op{Fact}_S(Y, w)$ by Lemma~\ref{l:fib exact}.
\begin{definition}
     Define the \emph{derived category of matrix factorizations of $w$ supported on $S$} to be 
     $$\op{MF}_S(Y, w) := H^0\op{Fact}_S(Y, w)/\op{LHZ}(Y, w).$$
\end{definition}

Assume $w$ is not a zero divisor and set $Z = \op{Crit}(w).$  Assume that $Z \subset X.$
\begin{lemma}\label{l:support}
    For $\cc E \in \op{MF}(Y, w)$ and $y \in Y \setminus Z$, there is a Zariski-open neighborhood $U$ of $y$ such that $\cc E|_U$ is contractible.
\end{lemma}

\begin{proof}
    Take $U'$ an affine neighborhood of $y$ contained in $Y\setminus Z.$  By construction, $U' \cap X$ is smooth, so $D_{\op{Sg}}(U' \cap X)$ is trivial.  Via Orlov's equivalence, this means that 
    $\cc E|_{U'}$ is isomorphic to $0$ in the derived category $\op{MF}(U', w)$, i.e. $\cc E|_{U '}$ is locally contractible.  One can then restrict to a smaller open neighborhood $U \subseteq U'$ on which $\cc E|_U$ is contractible.
\end{proof}
By the above, every matrix factorization of $w$ is supported on the critical locus $Z = \op{Crit}(w)$.  We obtain:
\begin{corollary}
    There is an equivalence 
    $$\op{MF}(Y, w) \cong \op{MF}_Z(Y, w).$$
\end{corollary}

\subsection{Functors}\label{ss:func}
\begin{definition}
Given $f \colon Y \to Y'$  a morphism of smooth quasi-projective varieties and regular functions $w \colon Y \to \CC$ and $w' \colon Y' \to \CC$, if $w = w' \circ f,$ we say $f$ is a \emph{morphism of Landau--Ginzburg models} and denote it by $$f\colon (Y, w) \to (Y', w').$$
\end{definition}
Given a morphism of LG models, there is a pullback functor
\[ f^* \colon \op{Fact}(Y', w') \to \op{Fact}(Y, w)\]
defined by pulling back all of the data of a factorization of $w'$.  This induces a pullback between derived categories $\op{MF}(Y', w') \to \op{MF}(Y, w),$ which we will also denote by $f^*$.

  Let $f\colon (Y, w) \to (Y', w')$ be a map of LG models.  
Set  
  $X = w^{-1}(0)$ and $X' = {w'}^{-1}(0).$
The following is proven in \cite[Proposition~6.1 and Remark~6.2]{PVStacks}.

\begin{lemma}
    Assume that $f|_X$ is proper.  Then the derived pushforward
    \\$f_*\colon \op{D}^b(X) \to \op{D}^b(X')$
    sends perfect complexes to perfect complexes, and induces a pushforward 
    $$f^{\op{Sg}}_*\colon \op{D}_{\op{Sg}}(X) \to \op{D}_{\op{Sg}}(X')$$
    between singularity categories.
\end{lemma}
When $w$ and $w'$ are not zero divisors, define the pushforward \\$f_*\colon \op{MF}(Y, w) \to \op{MF}(Y', w')$ by 
\begin{equation}\label{e:push0}f_* = (\Sigma ')^{-1} \circ f_*^{\op{Sg}} \circ \Sigma,\end{equation}
where
\begin{align*}
    \Sigma\colon \op{MF}(Y, w) \to \op{D}_{\op{Sg}}(X) ,\;\;\;
    \Sigma'\colon \op{MF}(Y', w') \to \op{D}_{\op{Sg}}(X')
\end{align*}
are the equivalences of Theorem~\ref{t:OrEq}.

Suppose  $v, w\colon Y \to \CC$ are two regular functions on $Y$.
 For $\cc E \in \op{Fact}(Y, v)$ and $\cc F \in \op{Fact}(Y, w)$, define $\cc E \otimes_{\cc O_Y} \cc F \in \op{Fact}(Y, v + w)$ to be the factorization  
 $$\cc E \otimes_{\cc O_Y} \cc F =\left(T_0, T_1, \phi_0^T, \phi_1^T\right),$$
where 
$$T_0 = E_1 \otimes F_1 \oplus E_0 \otimes F_0 ,\;\;\; T_1 = E_1 \otimes F_0 \oplus E_0 \otimes F_1,$$
with 
$$\phi^T_0 = \left( \begin{array}{cc}-\phi^F_1 &  \phi^E_0 \\
\phi^E_1 & \phi^F_0
\end{array}\right),\;\;\; \phi^T_1 = \left( \begin{array}{cc}-\phi^F_0 &  \phi^E_0 \\
\phi^E_1 & \phi^F_1 
\end{array}\right).$$
This defines a dg-functor
$$\otimes_{\cc O_Y}\colon \op{Fact}(Y, v) \otimes \op{Fact}(Y, w) \to \op{Fact}(Y, v + w)$$
and
induces the derived functor
$$-\otimes_{\cc O_Y} \cc F\colon \op{MF}(Y, v) \to \op{MF}(Y, v + w).$$

There is also a dg-functor 
$$\mathcal{H}om_Y(-,-)\colon \op{Fact}(Y, v)^{\op{op}} \otimes \op{Fact}(Y, w) \to \op{Fact}(Y, w-v), $$
and the associated derived functor
$$\RR \mathcal{H}om_Y(\cc E, -)\colon \op{MF}(Y, w) \to \op{MF}(Y, w-v).$$  By abuse of notation, let $\cc O_Y$ denote the matrix factorization of the zero function:
$$(\cc O_Y, 0, 0, 0).$$  Then for $\cc E \in \op{MF}(Y, w)$, define $\cc E^\vee \in \op{MF}(Y, -w)$ to be $\RR \mathcal{H}om_Y(\cc E, \cc O_Y).$
For $\cc E, \cc F \in \op{MF}(Y, w)$, by \cite[Lemma 3.31]{BFKKer}, we have
\begin{equation}\label{e:homtens}
    \RR \mathcal{H}om_Y(\cc E, \cc F) \cong \cc E^\vee \otimes_{\cc O_Y} \cc F
\end{equation}
in $\op{MF}_Z(Y, 0).$
Note that if $\cc E, \cc F \in \op{MF}(Y, w)$, the support of both $\cc E^\vee$ and $\cc F$ is contained in $Z = \op{Crit}(w).$  For $y \notin Z$, $\cc F$ is contractible near $y$ by Lemma~\ref{l:support} so $\cc E^\vee \otimes_{\cc O_Y} \cc F$ is as well.  Thus the object in \eqref{e:homtens} is supported on $Z$.  

In particular, there is a dg-functor
$$\otimes_{\cc O_Y}\colon \op{Fact}(Y, -w) \otimes \op{Fact}(Y, w) \to \op{Fact}_Z(Y, 0)$$
and an associated map
$$\otimes_{\cc O_Y}\colon K_0(\op{MF}(Y, -w)) \otimes K_0(\op{MF}(Y, w)) \to K_0(\op{MF}_Z(Y, 0)). $$

If $f\colon Y \to Y'$ is a morphism which is proper when restricted to $Z$, there is also a derived pushforward
 $\RR f_*\colon \op{MF}_Z(Y, 0) \to \op{MF}(Y', 0)$, although 
it cannot be defined using \eqref{e:push0}.  Instead one may use injective resolutions to define the pushforward, as in the case of the usual derived category.
We focus on the special case of a map to a point, which is all we will need in this paper.
Consider the category $\op{MF}_Z(Y, 0)$ where $Z = \op{Crit}(w)$ is proper and let $p\colon Y \to pt = \spec(\CC)$ be the map to a point.
Define
$$\RR p_*\colon \op{MF}_Z(Y, 0) \to \op{MF}(pt , 0)$$
by \[
  \mathbf R p_*(\cc E) := p_*(\cc I) = \Gamma(Y,\cc I),
\]
where $\cc I$ is an injective resolution of $\cc E$.
Such a resolution is unique up to homotopy so the homotopy class of  $p_*(\cc I)$ is well-defined.  It may be computed by a \v{C}ech resolution with respect to a finite affine cover.  By the spectral sequence in the proof of
Proposition~\ref{p:chiZ2} below, its cohomology is finite dimensional, because each
$\cc H^q(\cc E)$ is coherent with support in the complete subvariety $Z$.
By \cite[Lemma~3.55]{BFKKer}, 
\begin{equation}\label{e:homtens2}
    \RR \op{Hom}_{\op{Fact}(Y, w)}(\cc E, \cc F) = \RR p_*\left( \cc E^\vee \otimes_{\cc O_Y} \cc F\right).
\end{equation}

\begin{definition}
    For $\cc E \in \op{Ob}\op{MF}_Z(Y, 0)$, define
    $$\chi^{\ZZ/2}(\cc E) := \dim \RR^0 p_*(\cc E)- \dim \RR^1 p_*(\cc E).$$

    For $\cc E, \cc F \in \op{Ob}\op{MF}(Y, w),$ define
    \begin{align*}
        \chi^{\ZZ/2}
    \left(\cc E, \cc F\right) &:= \chi^{\ZZ/2}\left( \RR \mathcal{H}om_{Y}(\cc E, \cc F)\right) \\
    & = \dim H^0\RR\op{Hom}_{\op{Fact}(Y, w)}(\cc E, \cc F) - \dim H^1\RR \op{Hom}_{\op{Fact}(Y, w)}(\cc E, \cc F).
    \end{align*}
\end{definition}

\begin{proposition}\label{p:chiZ2}
Given $\cc E, \cc F \in \op{Ob}\op{MF}(Y, w),$
\begin{equation} 
    \chi^{\ZZ/2}
    \left(\cc E, \cc F\right)  = \chi(\cc H^0(\cc E^\vee \otimes_{\cc O_Y} \cc F)) - \chi( \cc H^1(\cc E^\vee \otimes_{\cc O_Y} \cc F)).
\end{equation}
\begin{proof}
    By \eqref{e:homtens2}, 
    \begin{align*}
        \chi^{\ZZ/2}(\cc E, \cc F) 
    &=  \dim \RR^0 p_* (\cc E^\vee \otimes_{\cc O_Y} \cc F) - \dim \RR^1 p_* (\cc E^\vee \otimes_{\cc O_Y} \cc F).
    \end{align*}
It thus suffices to show that for a two-periodic complex  $\cc G$ of vector bundles on  $Y$ with support on the complete subvariety $Z$, 
\begin{equation}
    \chi^{\ZZ/2}(\cc G) = \chi(\cc H^0(\cc G)) - \chi(\cc H^1(\cc G)).
\end{equation}
Following \cite[Section~3]{BW}, by choosing a finite affine open cover $\cc U = \{U_1, \ldots, U_N\}$ of $Y$ and applying the \v{C}ech construction to $\cc G_0$ and $\cc G_1$, we obtain a double complex $\check C(\cc U, \cc G)$, which is $\ZZ/2$-graded in the vertical direction.  This in turn yields a two-periodic spectral sequence
with $E_2$ page 
$$E^{p,q}_2 = H^p(Y, \cc H^q(\cc G)), p \geq 0, q \in \ZZ/2.$$
Since the cover is finite, the filtration of $\check C(\cc U, \cc G)$ by \v{C}ech degree is finite, and the spectral sequence 
converges to 
$$\RR^{p+q} p_*(\cc G).$$  
For each $r \geq 2$, the map $d_r\colon E^{p,q}_r \to E^{p+r,q-r+1}_r$ changes the total degree by 1, and so the alternating sum 
$$\sum_{q = 0,1} \sum_{p \geq 0} (-1)^{p+q} \dim E^{p,q}_r$$
is independent of $r$.
The result follows. \end{proof}
    
\end{proposition}

\section{Critical topological $K$-theory}\label{s:ctK}
Let $(Y, w)$ be an LG model as in the previous section with $w$ not a zero divisor, and let $X = w^{-1}(0)$. 
Define the open subset
$$Y_{<0} := \op{Re}(w)^{-1}(-\infty, 0),$$
  i.e. $Y_{<0}$ is the preimage under $w$ of the half plane where the real part is negative. 
Let $Z = \op{Crit}(w) = \{dw= 0\}$.  
\begin{assumption}
We always assume that $Z \subset X$, and that $Z$ is compact.
 \end{assumption}

\begin{definition}\label{d:pair}
    Let $(A, B)$ be a pair of topological spaces.  Define $K^0_{\op{top}}(A, B)$ to be the free abelian group generated by isomorphism classes of finite complexes  $$0 \to E_n \to E_{n-1} \to \cdots \to E_0 \to 0,$$
of vector bundles on $A$, exact on $B$, subject to the following three relations:
\begin{enumerate}
    \item \label{id1} If $$0 \to E_\bullet ' \to E_\bullet \to E_\bullet '' \to 0$$
    is an exact sequence of such complexes then 
    $[E_\bullet] = [E_\bullet '] + [E_\bullet ''];$
    \item \label{id2} If $E_\bullet$ is exact on $A$, then $[E_\bullet] = 0$ in $K^0_{\op{top}}(A,B);$
    \item \label{id3} If $E_\bullet$ is a complex on $A \times [0, 1]$ which is exact on $B \times [0, 1]$, then $[E_\bullet(0)] = [E_\bullet(1)]$, where $E_\bullet(t)$ denotes the restriction to $A = A\times \{t\}.$
\end{enumerate}
\end{definition} 
In the special case that $U$ is a smooth complex manifold and $Z$ is a closed subspace, 
there is a 
Thom--Gysin isomorphism \cite[Section~1.5]{BFMKtheory}: $$h_{\op{top}}\colon K^0_{\op{top}}(U, U\setminus Z) \xrightarrow{\cong} K^0_{\op{top}}(\CC^n, \CC^n \setminus Z) =: K_0^{\op{top}}(Z).$$

 Let $U$ be a Euclidean neighborhood of $Z$ and consider the pair
$(U, U_{<0})$ where $U_{<0} = Y_{<0} \cap U$.
Given another such neighborhood $V$ of $Z$ with $V \subset U$, we have a pullback $K^0_{\op{top}}(U, U_{<0}) \to K^0_{\op{top}}(V, V_{<0})$ in topological $K$-theory.
\begin{definition}\label{d:crit}
    Define the \emph{critical (topological) $K$-theory} of $(Y, w)$ to be the direct limit
    $$\cc K^0(Y, w) := \varinjlim_{U \supset Z} K^0_{\op{top}}(U, U_{<0}),$$
    over all neighborhoods $U$ of $Z$.

    Define 
    $$\cc H(Y, w) := \varinjlim_{U \supset Z} H^*(U, U_{<0}; \QQ),$$
    over all neighborhoods $U$ of $Z$.
\end{definition}

Let $\cc E = (E_0, E_1, \phi_0, \phi_1) \in \op{Ob}\left( \op{MF}(Y, w)\right)$ be a matrix factorization of $w$.  Because $\phi_i \circ \phi_{i+1 \mod 2} = w \cdot \op{Id}$, both $\phi_0$ and $\phi_1$ are isomorphisms away from $X.$  
Thus the  complex of vector bundles
\begin{equation}\label{e:assoc}
    E_\bullet:= E_1 \xrightarrow{\phi_1} E_0\end{equation}
is exact on $Y \setminus X.$

Given an open neighborhood $U$ of $Z$, consider the map of pairs 
$ (U, U_{<0}) \to (Y, Y \setminus X).$  
By taking the limit over all such open neighborhoods, the pullbacks $$ K^0_{\op{top}}(Y, Y\setminus X) \to K^0_{\op{top}}(U, U_{<0})$$  induce a map  \begin{equation}\label{e:pullbacklim}
    i^*_{<0}\colon K^0_{\op{top}}(Y, Y\setminus X) \to \cc K^0(Y, w). 
\end{equation}
 For a matrix factorization $\cc E$, consider the associated class in critical $K$-theory
\begin{equation}
\label{e:ayw1}  i_{<0}^*\left(\alpha^*(E_\bullet)\right) \in \cc K^0(Y, w),
\end{equation}
where $\alpha^* \colon K^0_{\op{alg}}(Y, Y\setminus X) \to K^0_{\op{top}}(Y, Y\setminus X)$ is the natural map taking a complex of locally free sheaves to the associated complex of topological vector bundles.

In \cite{ShoeTopChern} we proved that \eqref{e:ayw1} induces a homomorphism
    $$\alpha_{(Y,w)}\colon K_0(\op{MF}(Y, w)) \to \cc K^0(Y, w).$$

For $Z$ a closed subset of a $C^\infty$-manifold $Y$, recall the localized Chern character $\ch_{\op{loc}}\colon K^0_{\op{top}}(Y, Y \setminus Z) \to H^*(Y, Y \setminus Z; \QQ)$ constructed by Iversen and Baum--Fulton--MacPherson \cite{Ive, BFM}.  
 The localized Chern character induces a map
    $$ \ch_{(Y,w)}\colon \cc K^0(Y, w) \to \cc H(Y, w).$$
By a slight abuse of notation, we will also denote the composition 
$$\ch_{(Y,w)} \circ \alpha_{(Y, w)}\colon K_0(\op{MF}(Y, w)) \to \cc H(Y, w)$$
by $\ch_{(Y,w)}$.

\subsection{A pairing on critical $K$-theory}\label{ss:pairing}
In this section we define a pairing 
$$\chi^{\op{top}}\colon \cc K^0(Y, -w) \otimes \cc K^0(Y, w) \to \ZZ.$$ 

Choose a Hermitian metric on $Y$ compatible with the complex structure and consider the gradient vector field $\nabla \op{Re}(w).$  Choose a bump function $b \colon Y \to [0,1]$  that is $1$ in a neighborhood of $Z$ and supported in a compact region containing $Z$.  Let $\Phi = b \cdot \nabla \op{Re}(w)$.

Let $\Psi_t$ denote the flow along $\Phi$ for time $t$.  Because $\Phi$ is compactly supported, it is complete. 
Consequently $\Psi_t$ is defined for all $t$.
Let $U$ be the open neighborhood of $Z$ given by $b^{-1}{(0,1]}$.  Then $\Psi_t\colon U \to U$  is a diffeomorphism.

\begin{lemma}\label{l:flow}
    For any point $y \in Y$ and $t\geq 0$,
    $$\op{Im}(w(\Psi_t(y))) = \op{Im}(w(y))$$
    and
    $$\op{Re}(w(\Psi_t(y))) \geq \op{Re}(w(y)).$$
\end{lemma}
\begin{proof}
    Let $$u = \op{Re}(w)\colon Y \to \mathbb R, \;\;\;\; v = \op{Im}(w)\colon Y \to \mathbb R,$$ so $\Phi = b \nabla u.$  Then
    \begin{align*}
        \frac{\partial}{\partial t} v(\Psi_t(y)) & = \nabla v(\Psi_t(y)) \bullet \frac{\partial}{\partial t} (\Psi_t(y)) \\
        &= b(\Psi_t(y)) (\nabla v(\Psi_t(y)) \bullet  \nabla u(\Psi_t(y))) \\
        &=0,
    \end{align*}
where the last equality is by the Cauchy--Riemann equations: $\nabla u(y) \bullet \nabla v(y)=0$ for all $y \in Y.$ This proves the first statement.  
For the second statement, note that
\begin{align*}
\frac{\partial}{\partial t} u(\Psi_t(y))
  &= b(\Psi_t(y)) |\nabla u(\Psi_t(y))|^2 \geq 0.
\end{align*}
\end{proof}
\begin{corollary}\label{c:flow}
    For $t>0$, 
    \begin{enumerate}
        \item \label{i1} $$\Psi_t(w^{-1}(\mathbb{R}_{>0})) \subset w^{-1}(\mathbb{R}_{>0});$$
        \item \label{i2} $$\Psi_t(U_{<0})  \supset U_{\leq 0} \setminus Z,$$
    \end{enumerate}
    where $U_{\leq 0} = U \cap \op{Re}(w)^{-1}(-\infty, 0].$
\end{corollary}
\begin{proof}
    Item \eqref{i1} is immediate from Lemma~\ref{l:flow}.  For item \eqref{i2}, note that if $x \in U$ and  $\nabla u(x) = 0$ then by the Cauchy--Riemann equations, $x \in Z.$  Thus for $y \in U \setminus Z,$ $b(y) > 0$ and $\nabla u(y) \neq 0$.  By Lemma~\ref{l:flow}, $u(\Psi_{-t}(y))$ is non-increasing as we increase $t$, with strictly negative derivative at $t = 0$.
Therefore for $y \in U_{\leq 0} \setminus Z,$ $$u(\Psi_{-t}(y))<u(y)\leq 0$$ for $t>0$.  Equivalently, $y \in \Psi_t(U_{<0}).$
\end{proof}
\begin{example}\label{e:pic}
    Here we visualize the flow in the simple example of $Y = \CC$, $w(z) = z^2.$  Letting $z = x + i y$, we have $\op{Re}(w)^{-1}(0) = \{x^2 = y^2\}$ and $Z$ is the origin.  In a sufficiently small neighborhood of the origin, $\Phi(x+iy) = 2x -2iy$
and
     $\Psi_t(x+iy) = x e^{2t} + iy e^{-2t}$.  
\usetikzlibrary{decorations.markings,arrows.meta}
 
\tikzset{
  flowline/.style={gray!70, thin,
    decoration={markings, mark=at position 0.55 with {\arrow{Stealth[length=4pt]}}},
    postaction={decorate}},
  region/.style={fill=blue!25, draw=none},
  bdry/.style={blue!70!black, thick},
}
 
\newcommand{\streamlines}{%
  \foreach \c in {0.4,1.2,2.4}{
    \foreach \sx/\sy in {1/1,-1/1,1/-1,-1/-1}{
      \draw[flowline, domain={\c/2}:2, samples=40, variable=\u]
        plot ({\sx*\u},{\sy*\c/\u});
    }
  }
  \foreach \d in {1,-1}{
    \draw[flowline] (0,2*\d) -- (0,0.06*\d);
    \draw[flowline] (0.06*\d,0) -- (2*\d,0);
  }
}
 
\newcommand{\axesframe}{%
  \draw[-{Stealth}] (-2.25,0) -- (2.35,0) node[right] {$x$};
  \draw[-{Stealth}] (0,-2.25) -- (0,2.35) node[above] {$y$};
  \draw[black!40] (-2,-2) rectangle (2,2);
}

\begin{tikzpicture}[scale=1]
 
\begin{scope}
  \clip (-2,-2) rectangle (2,2);
  \fill[region] (0,0) -- (-2,2) -- (2,2) -- cycle;
  \fill[region] (0,0) -- (-2,-2) -- (2,-2) -- cycle;
  \draw[bdry, dashed] (-2,-2) -- (2,2);
  \draw[bdry, dashed] (-2,2) -- (2,-2);
  \streamlines
\end{scope}
\axesframe
\fill[white] (0,0) circle (1.6pt); \draw (0,0) circle (1.6pt);
\node[fill=blue!25,inner sep=1pt] at (0.4,1.3) {$U  _{<0}$};
\node[fill=blue!25,inner sep=1pt] at (0.4,-1.3) {$U_{<0}$};
\node[blue!60!black, fill=white, inner sep=1pt, font=\small, right] at (2.05,1.6) {$|y| = |x|$};
\node[align=center] at (0,-2.75)
  {$Y_{<0} = \{\, |y| > |x| \,\}$};
 
\draw[-{Stealth[length=7pt]}, very thick] (3.05,.4) -- node[above=2pt]{$\Psi_t$} (4.35,.4);
\node[font=\footnotesize, align=center] at (3.7,-0.25)
  {flow of\\ $\nabla \operatorname{Re}(w)$};
 
\begin{scope}[xshift=7.2cm]
  \begin{scope}
    \clip (-2,-2) rectangle (2,2);
    \fill[red!25] (0,0) -- (2,1) -- (2,2) -- (-2,2) -- (-2,1) -- cycle;
    \fill[red!25] (0,0) -- (2,-1) -- (2,-2) -- (-2,-2) -- (-2,-1) -- cycle;
    \draw[black!60, dashed] (-2,-2) -- (2,2);
    \draw[black!60, dashed] (-2,2) -- (2,-2);
    \draw[bdry, dashed] (-2,-1) -- (2,1);
    \draw[bdry, dashed] (-2,1) -- (2,-1);
    \streamlines
  \end{scope}
  \axesframe
  \fill[white] (0,0) circle (1.6pt); \draw (0,0) circle (1.6pt);
  \node[fill=red!25,inner sep=1pt] at (-0.75,1.65) {$\Psi_t(U_{<0})$};
  \node[fill=red!25,inner sep=1pt] at (-0.75,-1.65) {$\Psi_t(U_{<0})$};
  \node[blue!60!black, fill=white, inner sep=1pt, font=\small, left] at (-2.05,-1.15)
    {$|y| = e^{-4t}|x|$};
  \node[align=center] at (0,-2.75)
    {$\Psi_t(Y_{<0}) = \{\, |y| > e^{-4t}\,|x| \,\}$};
\end{scope}
 
\begin{scope}[shift={(-1.6,-3.8)}]
  \fill[blue!25] (0,0) rectangle (0.35,0.25);
  \node[right, font=\small] at (0.4,0.12) {$Y_{<0}$};
  \fill[red!25] (2.2,0) rectangle (2.55,0.25);
  \node[right, font=\small] at (2.6,0.12) {$\Psi_t(Y_{<0})$};
  \draw[gray!70, thin, -{Stealth[length=4pt]}] (6.3,0.12) -- (6.8,0.12);
  \node[right, font=\small] at (6.85,0.12) {flow lines: $xy=\text{const}$};
\end{scope}
 
\end{tikzpicture}

\end{example}

For $t>0$, $\Psi_t(U_{<0})$ is an open subset of $U$ which contains 
$$U_{\leq 0} \setminus Z.$$
In particular, 
$$U_{>0} \cup \Psi_t(U_{<0}) = U \setminus Z.$$

Denote by  $\wt {\cc K}(Y, w)$ the limit 
$$\lim_{U \supset Z} K^0_{\op{top}}(U, U_{\leq 0} \setminus Z).$$

\begin{definition}
    Given a class $E_\bullet \in \cc K^0(Y, w),$ let $\hat E_\bullet \in K^0_{\op{top}}(U, U_{<0})$ be a complex of vector bundles defined on some $U \supset Z$ which represents $E_\bullet.$  Choose a bump function $b\colon Y \to [0,1]$ as above such that $b^{-1}(0,1]$ is contained in $U$.  Let $\Psi^b$ denote the flow $\Psi$ with respect to the specific bump function $b$.  
    Define   \begin{equation}\label{e:tilde}
        \wt E_{\bullet} = (\Psi_{-t}^b)^*(\hat E_\bullet) \in \wt{\cc K}(Y, w)
    \end{equation}
    where $t$ is a choice of positive real number.
\end{definition}

\begin{proposition} 
The operation in \eqref{e:tilde}
induces a well-defined map 
\begin{align*}
    \cc K^0(Y, w) \to \wt{\cc K}(Y, w) \\
    E_\bullet \mapsto \wt E_\bullet 
\end{align*}
More precisely, 
    the class $ \tilde E_\bullet \in \wt{\cc K}(Y, w)$ is independent of the choice of bump function $b$,  of $t>0$, of Hermitian metric on $Y$, and representative $\hat E_\bullet$ in $K^0_{\op{top}}(U, U_{\leq 0} \setminus Z)$.

\end{proposition}

\begin{proof}
    Given two bump functions $b_0$ and $b_1$ with compact support as above, consider the open neighborhoods $U_i = b_i^{-1}{(0,1]}$ of $Z$.  Define a homotopy $$B\colon [0,1] \times Y \to [0,1]$$ between $b_0$ and $b_1$
    given by $B(s, y) = (1-s)b_0(y) + sb_1(y).$  Let $\Psi_{s, t}$ denote the flow associated to the vector field $B(s, - ) \nabla \op{Re}(w).$  Fixing  $t>0$ and varying $s \in [0, 1]$, we obtain a homotopy of complexes
    $\Psi_{s, -t}^*(E_\bullet)$ between $\Psi_{0, -t}^*(E_\bullet)$ and $\Psi_{1, -t}^*(E_\bullet)$.  
    For all $s$, these complexes are exact on $(U_0 \cap U_1)_{\leq 0} \setminus Z.$
    Thus they represent the same class in $\wt{\cc K}(Y, w).$

    Varying the choice of $t>0$ in \eqref{e:tilde} or the choice of Hermitian metric on $Y$ similarly leads to homotopic complexes.

    Given two complexes  $\hat E^1_\bullet \in K^0_{\op{top}}(U^1, U^1_{<0})$ and $\hat E^2_\bullet \in K^0_{\op{top}}(U^2, U^2_{<0})$ both representing the same element $E_\bullet \in \cc K^0(Y, w)$, choose a sufficiently small open set $U \subset U^1 \cap U^2$ such that the restrictions of $\hat E_\bullet^1$ and $\hat E_\bullet^2$ agree in $K^0_{\op{top}}(U, U_{<0})$.  Then for a choice of bump function $b$ supported in $U$, 
    $$(\Psi_{-t}^b)^*(\hat E_\bullet^1)=(\Psi_{-t}^b)^*(\hat E_\bullet^2).$$
\end{proof}

Note that $(U_{>0}\setminus Z) \cup (U_{\leq 0}\setminus Z) = U \setminus Z.$ Therefore,
for $G_\bullet \in \cc K^0(Y, -w), F_\bullet \in \cc K^0(Y, w)$, the product
    $ G_\bullet \otimes \wt F_\bullet$ lies in  \begin{equation}\label{e:exc}
        \lim_{U \supset Z} K^0_{\op{top}}(U, U \setminus Z) = K^0_{\op{top}}(Y, Y\setminus Z),
    \end{equation}
where the equality is by excision.

    Let $p\colon Z \to pt$ be the projection to a point.  There is a pushforward map
\begin{align*}
    p_!\colon &K^{\op{top}}_*(Z) \to K^{\op{top}}_*(pt).
\end{align*} 
\begin{definition}
Define the linear map
$$ -\wt \otimes - \colon \cc K^0(Y, -w) \otimes \cc K^0(Y, w) \to K^0_{\op{top}}(Y, Y\setminus Z)$$
by, for $G_\bullet \in \cc K^0(Y, -w), F_\bullet \in \cc K^0(Y, w)$,
     $$G_\bullet \wt \otimes  F_\bullet= G_\bullet \otimes \wt F_\bullet. $$
Define the topological Euler characteristic:
\begin{align*}\chi^{\op{top}}(-,-) \colon \cc K^0(Y, -w) \otimes \cc K^0(Y, w) &\to \ZZ \\
\chi^{\op{top}}(G_\bullet, F_\bullet):= \rk p_! h_{\op{top}} \left( G_\bullet \wt \otimes  F_\bullet\right).\end{align*}
    where 
    $h_{\op{top}}\colon K^0_{\op{top}}(Y, Y\setminus Z) \to  K_0^{\op{top}}(Z)$
    is the Thom--Gysin map and \\
$\rk\colon K^{\op{top}}_*(pt) \to \ZZ$
denotes the virtual rank, given by 
$\rk([V] - [W]) = \dim(V) - \dim(W).$
\end{definition}

\begin{remark}
Suppose that $G_\bullet\in \cc K^0(Y, -w), F_\bullet \in \cc K^0(Y, w)$ are represented by complexes $\hat G_\bullet\in K^0_{\op{top}}(U, U_{>0})$ and $\hat F_\bullet \in K^0_{\op{top}}(U, U_{<0})$.  Let $b$ be a bump function supported on $U$.
We may express the refined tensor product  $\wt \otimes$ more symmetrically via the following identity in $ K^0_{\op{top}}(U, U \setminus Z)$:
\begin{align*}
    [\hat G_\bullet \otimes (\Psi^b_{-1})^*(\hat F_\bullet)] &= [(\Psi^b_{1/2})^*\left(\hat G_\bullet \otimes (\Psi^b_{-1})^*(\hat F_\bullet)\right)] \\ &=
    [(\Psi_{1/2}^b)^*(\hat G_\bullet) \otimes (\Psi_{-1/2}^b)^*(\hat F_\bullet)] \\&=
     [\wt G_\bullet \otimes \wt F_\bullet],
\end{align*}
where the last line is due to the fact that the flow associated to the function $-w$ is the reverse of the flow for $w$.  Consequently, $G_\bullet \wt \otimes  F_\bullet=\wt G_\bullet \otimes \wt F_\bullet. $
\end{remark}
An analogous definition may be made in cohomology:
\begin{definition}
    For $\theta \in \cc H(Y, -w)$, $\phi \in \cc H(Y, w)$, define
    $$\theta \wt \cup \phi \in \lim_{U \supset Z} H^*(U, U \setminus Z; \QQ) = H^*(Y, Y\setminus Z; \QQ)$$ by
    $$\theta \wt \cup \phi = 
     \hat \theta \cup (\Psi_{-1}^b)^*(\hat \phi),$$
where $\hat \theta$ and  $\hat \phi$ are representatives of $\theta \in \cc H(Y, w)$ and $\phi \in \cc H(Y, w)$ lying in $ H^*(U, U_{>0}; \QQ)$ and $ H^*(U, U_{<0}; \QQ)$ respectively, for some $U$ and $b$ is a bump function supported on $U$.

\end{definition}

\section{Localized Chern character}

In this section we define, for $\cc E$ a matrix factorization of $w$ not a zero divisor, a \emph{localized} version of the class $\alpha_{(Y, w)}$ of Section~\ref{s:ctK}
defined previously.  We show that $\alpha_{(Y, w)}^{Z}(\cc E)$ represents $\wt {\alpha_{(Y, w)}(\cc E)}$ in $\wt{\cc K}(Y, w).$  

The construction is based on an idea of Atiyah \cite[Lemma~2.6.10]{Atiyah}.  
Let us represent classes in $K^0_{\op{top}}(Y, Y\setminus X)$ by finite complexes of topological vector bundles exact off $X.$
Suppose    
    \[V_\bullet =  \cdots \to 0 \to V_j \xrightarrow{d_j} \cdots \xrightarrow{d_{k-1}} V_k \to 0 \to \cdots 
    \]
    is such a complex.  Choose Hermitian metrics on each $V_i$ and let $d_i^*\colon V_{i+1} \to V_i$ denote the adjoint of $d_i$ with respect to the given metrics. Then the two-term complex
    $$\oplus_i V_{2i+1} \xrightarrow{\oplus_i d_{2i+1} + \oplus_i d_{2i}^*} \oplus_{i} V_{2i},$$
is equal to $V_\bullet$ in $K^0_{\op{top}}(Y, Y\setminus X)$.

We adapt the above to the setting of matrix factorizations.
Given a matrix factorization $\cc E = (E_0, E_1, \phi_0, \phi_1)$, choose Hermitian metrics on $E_0$ and $E_1.$  Define the 2-term complex
$$\hat \alpha(\cc E) = E_1 \xrightarrow{\phi_1 - \phi_0^*} E_0,$$
where $\phi_0^*$ is the adjoint of $\phi_0$ with respect to the given metrics.

We begin with two results on when $\hat \alpha(\cc E)$ is exact.
Let $E_i(y)$ denote the fiber of $E_i$ over $y \in Y$.
\begin{proposition}\label{p:iso2}
    For $y \in Y \setminus w^{-1}(\mathbb{R}_{\geq 0})$, the map 
    $$D(y) = \phi_1(y) - \phi_0^*(y)$$
    is an isomorphism.
\end{proposition}

\begin{proof}
 For a given choice of Hermitian metrics on $E_0(y)$ and $E_1(y),$  define the map of vector spaces
$$D(y) = \phi_1(y) - \phi_0^*(y)\colon E_1(y) \to E_0(y)$$
where  $\phi_0^*(y)$ is the adjoint of $\phi_0(y)$ with respect to the chosen metrics.  Consider the map $D(y)^* D(y)\colon E_1(y) \to E_1(y)$.
    \begin{align} \nonumber
        D(y)^*D(y) &= (\phi_1^*(y) - \phi_0(y))(\phi_1(y) - \phi_0^*(y)) \\ \nonumber
        &= \phi_1^*(y) \phi_1(y) + \phi_0(y) \phi_0^*(y) - \phi_1^*(y)\phi_0^*(y) - \phi_0(y)\phi_1(y) \\ \nonumber
        &=\phi_1^*(y) \phi_1(y) + \phi_0(y) \phi_0^*(y) - (w \cdot\op{Id})^* - w \cdot\op{Id}
        \\
        &=\phi_1^*(y) \phi_1(y) + \phi_0(y) \phi_0^*(y) - 2 \op{Re}(w(y)) \cdot\op{Id}. \label{e:DD}
    \end{align}
    For $\vec v \in E_1(y),$
    \begin{align} \nonumber
        \br{D(y)^* D(y) \vec v, \vec v} &= ||\phi_1(y) \vec v||^2 + ||\phi_0^*(y) \vec v||^2 - 2 \op{Re}(w(y)) ||\vec v||^2 \\ \nonumber
        &\geq 2||\phi_1(y) \vec v|| ||\phi_0^*(y) \vec v||- 2 \op{Re}(w(y)) ||\vec v||^2 \\ \nonumber
        &\geq 2 |\br{\phi_1(y) \vec v, \phi_0^*(y) \vec v}|- 2 \op{Re}(w(y)) ||\vec v||^2 \\
        &= 2\left( |w(y)| - \op{Re}(w(y))\right)||\vec v||^2.
    \end{align}
Thus for $\vec v \neq \vec 0$, $\br{D(y)^* D(y) \vec v, \vec v}$ is a positive number unless  $|w(y)| = \op{Re}(w(y)).$  The latter happens only when $w(y) \in \mathbb{R}_{\geq 0}.$
Assuming $w(y) \notin \mathbb{R}_{\geq 0}$, $D(y)^*D(y)$ is an isomorphism, thus so is $D(y)$.
    
\end{proof}

\begin{proposition}\label{p:iso}
    If a factorization $\cc E$ is exact when restricted to the fiber over $x \in X$, then 
$\phi_1(x) - \phi_0^*(x)$ is an isomorphism. 
\end{proposition}
\begin{proof}

By \eqref{e:DD},
\begin{align*}D(x)^* D(x) 
& =\phi_1^*(x) \phi_1(x) + \phi_0(x) \phi_0^*(x)
\end{align*}
for $x \in X.$
Then for $\vec v \in E_1(x)$, 
\begin{equation} \label{e:Hermes}
    \br{D(x)^* D(x) \vec v, \vec v} = \br{\phi_1\vec v, \phi_1\vec v} + \br{\phi_0^* \vec v, \phi_0^* \vec v}.
\end{equation} 
If $\cc E$ is exact when restricted to a fiber over $x \in X$, then if  $\vec v \in \ker(\phi_1(x))$,  $\vec v \in \op{im}(\phi_0(x))$ and therefore does not lie in $\ker(\phi_0^*(x))$.  Thus \eqref{e:Hermes} is nonzero for all $\vec v \neq 0$.  In particular $D(x)^* D(x)$ is an isomorphism, so $D(x)$ is an isomorphism at $x$. 
\end{proof}

\begin{definition}
For $S$ a closed subvariety of $Z$, define the \emph{topological critical $K$-theory of $w$ with support in $S$} to be 
$$ \cc K^0_{S}(Y, w) :=\lim_{U \supset S} K^0_{\op{top}}\left(U,  U \setminus (w^{-1}(\mathbb{R}_{> 0}) \cup S)\right).$$

    Define the localized critical $K$-theory of $w$ to be 
   $$ \cc K^0_{Z}(Y, w) := \cc K^0_{Z}(Y, w).$$
\end{definition}

\begin{theorem}\label{t:chloc}
    There is a well-defined $S$-localized Chern character 
    \begin{align*}
        \alpha_{(Y, w)}^{S}\colon K_0\left(\op{MF}_S(Y, w)\right) &\to \cc K^0_{S}(Y, w) \\
        [\cc E] &\mapsto [\hat \alpha(\cc E)].
    \end{align*}
\end{theorem}

\begin{proof}
We first show that $\cc E \mapsto [\hat \alpha(\cc E)]$ gives a well-defined map  
$$\op{Ob}(\op{MF}_S(Y, w)) \to K^0_{\op{top}}\left(Y, Y \setminus   (w^{-1}(\mathbb{R}_{> 0}) \cup S)\right).$$

Let $\cc E$ be a matrix factorization.  
We need to show that $\hat \alpha(\cc E)$ is exact on $ Y \setminus   (w^{-1}(\mathbb{R}_{> 0}) \cup S).$ 
 Take $x \in X \setminus S$.
By Definition~\ref{d:support}, 
    \[
   \cdots \to E_0(x) \xrightarrow{\phi_0(x)} E_1(x) \xrightarrow{\phi_1(x)} E_0(x) \xrightarrow{\phi_0(x)} E_1(x)\to \cdots 
    \]
    is an exact two-periodic complex.  
Then, by Proposition~\ref{p:iso}, for a given choice of Hermitian metrics on $E_0$ and $E_1$, for each $x \in X \setminus S$,
$\phi_1(x) - \phi_0^*(x)$ is an isomorphism.  
On the other hand, by Proposition~\ref{p:iso2}, $\phi_1(y) - \phi_0^*(y)$ is an isomorphism for $y \in Y\setminus  (w^{-1}(\mathbb{R}_{\geq 0})).$
Therefore $\hat \alpha(\cc E)$ is exact on $(X\setminus S) \cup (Y \setminus \{w^{-1}(\mathbb{R}_{\geq 0})\}) = Y \setminus (w^{-1}(\mathbb{R}_{>0}) \cup S)$ and thus
$[\hat \alpha(\cc E)]$ defines an element of $K^0_{\op{top}}(Y, Y \setminus (w^{-1}(\mathbb{R}_{>0}) \cup S))$.
We note that this element is independent of the choice of Hermitian metrics on $E_0$ and $E_1$ used to define $\phi_0^*$.  This is due to the fact that all choices of metric are homotopic to one another, thus a change in metrics does not change the homotopy class of the complex $E_1 \xrightarrow{\phi_1 - \phi_0^*} E_0$.
We may then restrict $[\hat \alpha(\cc E)]$ to any open subset $U \supset S,$ thus obtaining an element in the direct limit.

    To show that this map is well-defined on elements of the Grothendieck group $K_0\left(\op{MF}_S(Y, w)\right),$ we first check that factorizations in $\op{LHZ}(Y, w)$ are mapped to zero.  If $\cc E$ is locally contractible, by Lemma~\ref{l:fib exact}  it is exact at any point $x \in X$.  Then by  Proposition~\ref{p:iso}, the map $\phi_1(x) - \phi_0^*(x)$ is an isomorphism at $x$ (regardless of the choices of Hermitian metrics on $E_0$ and $E_1$).  Therefore it is an isomorphism in a neighborhood $U_x$ of $x$.  Taking the union
    $$U = \bigcup_{x \in X} U_x,$$
    we see that $\hat \alpha(\cc E)$ is exact on all of $U$.  Therefore it represents $0$ in \\ $K^0_{\op{top}}\left(U,  U \setminus (w^{-1}(\mathbb{R}_{> 0}) \cup S)\right).$

    Given a map $\cc E \xrightarrow{f} \cc F$ of factorizations of $w$, we check that 
    \begin{align}
        \hat \alpha (C(f)) = \hat \alpha (\cc F) - \hat \alpha(\cc E).
    \end{align}
  For $t\in [0,1]$, consider the map $t \cdot f\colon \cc E \to \cc F$ and apply $\hat \alpha$ to the cone $C(t\cdot f)$.  This yields a homotopy between $\hat \alpha (C(f))$ and $\hat \alpha (C(0)) = \hat \alpha (\cc F) + \hat \alpha(\cc E[1]).$  Thus they represent the same class in $\cc K^0_{S}(Y, w)$.  But 
  $\hat \alpha(\cc E[1]) = E_0 \xrightarrow{\phi_1^* - \phi_0} E_1,$ which is homotopic to
   $- \hat \alpha(\cc E)$ by a standard rotation homotopy.

If $f\colon \cc E \to \cc F$ is a homotopy equivalence then the cone $C(f)$ is contractible.  
By the previous two paragraphs we conclude that $\hat \alpha(\cc E) = \hat \alpha(\cc F)$ in topological $K$-theory.  
This also implies that for distinguished triangles
    $$\cc E \xrightarrow{} \cc F \xrightarrow{} \cc G,$$
    we have $\hat \alpha (\cc F) = \hat \alpha(\cc E) + \hat \alpha(\cc G)$.  
By the same argument, if $f\colon \cc E \to \cc F$ is a morphism such that $C(f) \in \op{LHZ}(Y, w)$, then again $\hat \alpha(\cc E) = \hat \alpha(\cc F)$, thus the map descends to the Grothendieck group of the Verdier quotient.
\end{proof}
We will be focused on the special case that $S = Z$.
\begin{corollary}  There is a well-defined localized Chern character
     \begin{align*}
        \alpha_{(Y, w)}^{Z}\colon K_0\left(\op{MF}(Y, w)\right) &\to \cc K^0_{Z}(Y, w) \\
        [\cc E] &\mapsto [\hat \alpha(\cc E)].
    \end{align*}
\end{corollary}

For a neighborhood $U$ of $Z$, we have 
$$U \setminus (w^{-1}(\mathbb{R}_{>0}) \cup Z) \supset U_{\leq 0} \setminus Z,$$ inducing a restriction map $$
\tilde i^*\colon \cc K^0_{Z}(Y, w) \to \wt{\cc K}(Y, w).$$
The following comparison shows that after applying this restriction to $\alpha_{(Y, w)}^{Z}(\cc E)$, we recover $\wt {\alpha_{(Y, w)}(\cc E)}.$
\begin{proposition}\label{p:locvtilde}
    For $\cc E \in \op{MF}(Y, w),$ 
    $$\tilde i^* \alpha_{(Y, w)}^{Z}(\cc E) = \wt {\alpha_{(Y, w)}(\cc E)}.$$
    
\end{proposition}   
\begin{proof}
Let $\cc E = (E_0, E_1, \phi_0, \phi_1)$. We must show that $$[E_1 \xrightarrow{\phi_1 - \phi_0^*} E_0] = [\Psi_{-1}^*(E_1 \xrightarrow{\phi_1} E_0)]$$
in $\wt {\cc K}(Y, w)$ (where we define $\Psi_t$ 
using any choice of Hermitian metric and bump function as in Section~\ref{ss:pairing}).
    By an identical argument to Proposition~\ref{p:iso2}, 
    the map $D_s(y) = \phi_1(y) - s \phi_0^*(y)$ is an isomorphism for $ y \in Y \setminus w^{-1}(\mathbb R_{\geq 0})$ for all $s>0.$  Therefore, the complexes
    $$E_1 \xrightarrow{D_s} E_0$$
    for $0 \leq s \leq 1$ provide a homotopy between $E_1 \xrightarrow{\phi_1} E_0$ and $E_1 \xrightarrow{\phi_1 - \phi_0^*} E_0$ which is exact on $U_{<0}$ for any neighborhood $U$ of $Z$.  The two complexes therefore represent the same class in $K^0_{\op{top}}(U, U_{<0}).$  
    Applying $\Psi_{-1}^*$ we see that 
    $$[\Psi_{-1}^*(E_1 \xrightarrow{\phi_1} E_0)] = [\Psi_{-1}^*(E_1 \xrightarrow{\phi_1 - \phi_0^*} E_0)] \in \wt {\cc K}(Y, w).$$

    By Item~\eqref{i1} of Corollary~\ref{c:flow}, for all $t\geq 0$,
    $\Psi_{-t}^*(E_1 \xrightarrow{\phi_1 - \phi_0^*} E_0)$ is exact on $U_{\leq 0} \setminus Z$.  Varying $t$ from $0$ to $1$, we conclude that 
    $$ [E_1 \xrightarrow{\phi_1 - \phi_0^*} E_0] = [\Psi_{-1}^*(E_1 \xrightarrow{\phi_1 - \phi_0^*} E_0)] \in \wt {\cc K}(Y, w).$$
    The conclusion follows. 
\end{proof}
From Proposition~\ref{p:locvtilde} we obtain the following.
\begin{corollary}\label{c:defvsloc}
Given $\cc E, \cc F \in \op{MF}(Y, w)$, we have
$$
\alpha_{(Y, -w)}(\cc E^\vee)\wt \otimes  \alpha_{(Y, w)}(\cc F)= \alpha_{(Y, -w)}^{Z}(\cc E^\vee)\otimes \alpha_{(Y, w)}^{Z}(\cc F)$$
in $K^0_{\op{top}}(Y, Y\setminus Z).$
\end{corollary}

\section{Two-periodic complexes}\label{s:tp}
In this section we define a map $\alpha_*^{\ZZ/2}$ from the Grothendieck group $ K_0\left( \op{MF}_Z(Y, 0)\right)$ to the topological $K$-group  $K^0_{\op{top}}(Y, Y\setminus Z)$, in analogy to the map
$$\alpha_*\colon K_0^{\op{alg}}(Z) \to K_0^{\op{top}}(Z)$$ defined in \cite{BFMKtheory}.  We then compare the two.
\begin{lemma}\label{l:exactfibers}
    Given a possibly infinite complex
    $$\cc E = \cdots \to E_{-1} \xrightarrow{\phi_{-1}} E_0 \xrightarrow{\phi_0} E_1 \to \cdots$$
    of finite-rank locally free sheaves over a smooth variety $U$, if $\cc E$ is acyclic (exact at each stalk) then it is exact at each fiber, that is,  for $x \in U$, the associated complex of vector spaces
    $$\cdots \to E_{-1}(x) \to E_0(x) \to E_1(x) \to \cdots$$
    is exact.
\end{lemma}

\begin{proof}
Fix a point $x \in U.$  Let $R=  \cc O_{U, x}$.  Consider the induced long exact sequence of $R$-modules
\begin{equation}\label{e:LES0}
 \cdots \to F_{-1} \xrightarrow{(\phi_{-1})_x} F_{0}\xrightarrow{(\phi_{0})_x} F_{1} \to \cdots 
\end{equation}
where $F_i = (E_i)_x$ is the stalk at $x.$  Let
$$Z_i = \ker(F_i \xrightarrow{(\phi_i)_x} F_{i+1}).$$
By exactness of the complex, we have that 
$$\op{im}(\phi_i)_x = \ker (\phi_{i+1})_x,$$
which yields short exact sequences 
\begin{equation}\label{e:SES}
    0 \to Z_i \to F_i \to Z_{i+1} \to 0
\end{equation}
of $R$-modules.

Because $U$ is smooth, $R$ is a regular local ring, and thus has finite global dimension equal to $n= \dim(U).$  Therefore 
\begin{equation}\label{e:extvan}
    \op{Ext}^k_R(Z_i, M) = 0
\end{equation}
for any $R$-module $M$ if $k>n$ and $i \in \ZZ.$

Since $F_i$ is free, $\op{Ext}^k_R(F_i, M) = 0$
for all $M$ if $k>0.$  Applying $\op{Ext}^k_R(-, M)$ to the short exact sequence \eqref{e:SES} we conclude that for $k\geq 1,$
\begin{equation}\label{e:exteq}
    \op{Ext}^k_R(Z_i, M) = \op{Ext}^{k+1}_R(Z_{i+1}, M).
\end{equation}
By repeated application of \eqref{e:exteq} together with \eqref{e:extvan} we deduce that for each $i$,
$$\op{Ext}^1_R(Z_{i+1}, M) = \op{Ext}^{n+1}_R(Z_{i+n+1}, M) = 0.$$  Thus $Z_{i+1}$ is a projective $R$-module.  Hence the short exact sequence \eqref{e:SES} splits as $F_i \cong Z_i \oplus Z_{i+1}$.  Choosing such a splitting for each $i$, we conclude that the sequence \eqref{e:LES0} is isomorphic to 
\[\cdots \to Z_{-1} \oplus Z_0 \to Z_0 \oplus Z_1 \to Z_1 \oplus Z_2 \to \cdots\]
with differential
\[
d_i = \left(\begin{array}{cc}
    0 & 1 \\
    0 & 0
\end{array}
\right)
\]
Tensoring with $k(x) = R/m_x$, we see that exactness is preserved.

\end{proof}
We now consider the special case of matrix factorizations of zero, i.e. of two-periodic complexes.
Let $Z \subset Y$ be a closed subset.  Let $\op{MF}_Z(Y, 0)$ denote the derived category of matrix factorizations of $0$ supported on $Z$.
\begin{proposition}
    There is a well-defined map 
   \begin{align}
      \alpha^{\ZZ/2}_*\colon 
    K_0\left( \op{MF}_Z(Y, 0)\right) &\to K^0_{\op{top}}(Y, Y\setminus Z) \\
    [\cc E] &\mapsto [E_1 \xrightarrow{\phi_1 - \phi_0^*} E_0].
   \end{align}    
\end{proposition}

\begin{proof}
Let  $\cc E$ be  a matrix factorization of $0$ supported on $Z$.  Then by definition, for any $x \in Y \setminus Z$, 
 \[
   \cdots \to E_0(x) \xrightarrow{\phi_0(x)} E_1(x) \xrightarrow{\phi_1(x)} E_0(x) \xrightarrow{\phi_0(x)} E_1(x)\to \cdots 
    \]
    is exact. 
    By Proposition~\ref{p:iso} $$\phi_1(x) - \phi_0^*(x)\colon E_1(x) \to E_0(x)$$ is an isomorphism at the fiber over $x$, so the complex $E_1 \xrightarrow{\phi_1 - \phi_0^*} E_0$ is exact away from $Z$, and thus defines an element of $K^0_{\op{top}}(Y, Y\setminus Z).$  The argument  that this induces a well-defined map on the Grothendieck group is the same as in the proof of Theorem~\ref{t:chloc}.
\end{proof}

The class $\alpha^{\ZZ/2}_*(\cc E)$ is also defined when $\cc E$ is a two-periodic complex of coherent sheaves. Concretely, one  first resolves $\cc E$ by a two-periodic complex of locally free sheaves and applies the map $\alpha^{\ZZ/2}_*$ to the resolution.  Although the well-definedness of this procedure follows from Remark~\ref{r:lfc}, we detail the key points below.
\begin{lemma}\label{l:resolve}
\begin{enumerate}
    \item \label{j1}    Given a two-periodic complex $\cc E$ of coherent sheaves on $Y$ supported on $Z$, there is a quasi-isomorphism $\cc T \to \cc E$ from a two-periodic complex of locally free sheaves of finite type supported on $Z$.
    \item \label{j2} Given two such resolutions, $\cc T_1, \cc T_2 \to \cc E$, 
    $$\alpha^{\ZZ/2}_*(\cc T_1) = \alpha^{\ZZ/2}_*(\cc T_2).$$
    \item \label{j3} If $\cc E$ is acyclic, and $\cc T \to \cc E$ is as in \eqref{j1}, then $\alpha^{\ZZ/2}_*(\cc T) = 0.$
\end{enumerate}
\end{lemma}
\begin{proof}
     The technique is a straightforward generalization of the argument for (non-periodic) complexes and appears in, e.g., the proof of  \cite[Proposition~3.14]{BFKKer}.  Briefly, the procedure is as follows.
Choose surjections of locally free sheaves 
$$V_0 \xrightarrow{f_0} E_0, V_1 \xrightarrow{f_1} E_1.$$
Construct the morphism in $Z^0\op{Fact}(Y, 0)$\footnote{Note that there is a minor typo in the vertical maps in \cite{BFKKer}.}
\[\begin{tikzcd}[ampersand replacement=\&]
\ar[r] \&V_1 \oplus V_0 \ar[d, "{\begin{pmatrix}f_1 & \phi_0 f_0\end{pmatrix}}"] \ar[r, "{{\begin{pmatrix} 
0 & 0 \\ 1 &  0 
\end{pmatrix}}}"] \& V_0 \oplus V_1  \ar[d, "{\begin{pmatrix} f_0& \phi_1 f_1\end{pmatrix}}"] \ar[r, "{{\begin{pmatrix} 
0 & 0 \\ 1 &  0 
\end{pmatrix}}}"] \& V_1 \oplus V_0 \ar[d, "{\begin{pmatrix}f_1& \phi_0 f_0\end{pmatrix}}"] \ar[r] \& \cdots\\
\ar[r] \& E_1 \ar[r, "\phi_1"] \& E_0 \ar[r, "\phi_0"] \& E_1 \ar[r]\& \cdots
\end{tikzcd}\]
Call the top complex $\cc P^0.$  Repeat this procedure for $\ker(\cc P^0 \to \cc E)$ to obtain a locally free two-periodic complex $\cc P^1$ and a map $\cc P^1 \to \cc P^0.$  Because $Y$ is regular, after $m = \dim(Y)$ steps the kernel will itself be locally free.  We obtain a bounded exact sequence 
\begin{align}
    \label{e:LES}
0 \to \cc P^m \to \cdots \to \cc P^0 \to \cc E \to 0 \end{align}
in $Z^0\op{Fact}(Y, 0).$
Let $\cc T$ denote the totalization of $\cc P^m \to \cdots \to \cc P^0$.  Then we have a quasi-isomorphism $\cc T \to \cc E$. Because $\cc E$ is acyclic off $Z$, so is $\cc T.$  By Lemma~\ref{l:exactfibers}, $\cc T$ is supported at $Z$ in the sense of Definition~\ref{d:support}.

For the second statement, suppose that $\cc T_1$ and $\cc T_2$ are both resolutions of $\cc E$ by locally free complexes, such that at least one resolution is surjective.  Then a resolution $\hat{\cc T}$ of the fiber product $\cc T_1 \times_{\cc E} \cc T_2$ maps quasi-isomorphically to each of $\cc T_i$.  The cone of $\hat{\cc T} \to \cc T_i$ is acyclic, thus 
$\alpha^{\ZZ/2}_*(\hat{\cc T}) = \alpha^{\ZZ/2}_*(\cc T_i)$ for each $i = 1,2$.

For the third statement, suppose $\cc E$ is acyclic.
Then $\cc T$ is acyclic as well.  By Lemma~\ref{l:exactfibers},
$\cc T$ is exact at each fiber.  Therefore by Proposition~\ref{p:iso}, the complex $\hat{\alpha}(\cc T)$ is exact everywhere and thus is zero in $K^0_{\op{top}}(Y, Y\setminus Z).$

\end{proof}

    Let 
    \[V_\bullet =  \cdots \to 0 \to V_j \xrightarrow{d_j} \cdots \xrightarrow{d_{k-1}} V_k \to 0 \to \cdots 
    \]
    be a finite complex of algebraic vector bundles on $Y$, exact off of $Z$.  We may construct from this a two-periodic complex  of vector bundles.  Let 
    $$E_0 = \oplus_{i} V_{2i} , \hspace{1 cm} E_1 = \oplus_{i} V_{2i+1}$$
    and define 
    $\phi_0 = \oplus_i d_{2i}\colon E_0 \to E_1$ and $\phi_1 = \oplus_i d_{2i+1} \colon E_1 \to E_0$.  
    \begin{definition}
    We will call $\cc E = (E_0, E_1, \phi_0, \phi_1)$ the \emph{folding} of $V_\bullet.$  This defines a map 
    $$f\colon K^0_{\op{alg}}(Y, Y\setminus Z) \to K_0(\op{MF}_Z(Y, 0)).$$
\end{definition}
\begin{lemma}
    The following diagram commutes
 \[
    \begin{tikzcd}
        K^0_{\op{alg}}(Y, Y\setminus Z) \ar[d, "f"] \ar[dr,"\alpha^*"] & \\
        K_0(\op{MF}_Z(Y, 0)) \ar[r, "\alpha^{\ZZ/2}_*"]& K^0_{\op{top}}(Y, Y\setminus Z).
    \end{tikzcd}
    \]
\end{lemma}
\begin{proof}
Given a finite complex of locally free sheaves  $V_\bullet$ exact off $Z$,  construct the folding 
    $\cc E = f(V_\bullet)$ as above.
Then $\alpha^{\ZZ/2}_*(\cc E)$ is given by the two-term complex
$$\oplus_i V_{2i-1} \xrightarrow{\oplus_i d_{2i-1} - \oplus_i d_{2i}^*} \oplus_{i} V_{2i}.$$  This is homotopic to $$\oplus_i V_{2i-1} \xrightarrow{\oplus_i d_{2i-1} + \oplus_i d_{2i}^*} \oplus_{i} V_{2i},$$
which agrees in $K^0_{\op{top}}(Y, Y\setminus Z)$ with $V_\bullet$ by \cite[Lemma~2.6.10]{Atiyah}.    
\end{proof}

\begin{definition}
    Following \cite[Section~2.2]{OhSr} define the map
    \begin{align*}
        h_{\op{alg}}^{\ZZ/2}\colon K_0(\op{MF}_Z(Y, 0))& \to K_0^{\op{alg}}(Z) \\
        [\cc E] &\mapsto [\cc H^0(\cc E)] - [\cc H^1(\cc E)].
    \end{align*}
\end{definition}
The class $[\cc H^0(\cc E)] - [\cc H^1(\cc E)]$ is preserved under homotopy, vanishes for $\cc E \in \op{LHZ}(Y, 0),$ and is compatible with triangles, therefore $h_{\op{alg}}^{\ZZ/2}$ is well-defined on the Grothendieck group of $\op{MF}_Z(Y, 0).$

\begin{proposition}\label{p:commy}
    The following diagram commutes
      \[
    \begin{tikzcd}
    K_0(\op{MF}_Z(Y, 0)) \ar[r, "h_{\op{alg}}^{\ZZ/2}"] \ar[d, "\alpha^{\ZZ/2}_*"] & K_0^{\op{alg}}(Z) \ar[d, "\alpha_*"] \\
  K^0_{\op{top}}(Y, Y\setminus Z) \ar[r, "h_{\op{top}}"] &  K_0^{\op{top}}(Z)
    \end{tikzcd}
    \]
\end{proposition}

\begin{proof}
It suffices to find, for any $\cc E \in \op{Ob}\left( \op{MF}_Z(Y, 0)\right)$, a finite complex $L_\bullet \in K^0_{\op{alg}}(Y, Y\setminus Z)$ such that \begin{enumerate}
    \item $h_{\op{alg}}^{\ZZ/2}(\cc E) = h_{\op{alg}}(L_\bullet)$ (where $h_{\op{alg}}(L_\bullet)$ is the alternating sum of the cohomology sheaves of $L_\bullet$); and
    \item $\alpha^{\ZZ/2}_*(\cc E) = \alpha^{\ZZ/2}_*(f(L_\bullet)).$
\end{enumerate} Given such an $L_\bullet,$ we have that 
\begin{align}
   h_{\op{top}} (\alpha^{\ZZ/2}_*(\cc E)) &= h_{\op{top}}(\alpha^{\ZZ/2}_*(f(L_\bullet))) 
    = h_{\op{top}}(\alpha^*(L_\bullet)) \\ \nonumber 
   & = \alpha_*(h_{\op{alg}}(L_\bullet)) 
    = \alpha_*(h_{\op{alg}}^{\ZZ/2}(\cc E)). 
\end{align}

Given $\cc E  = (E_0, E_1, \phi_0, \phi_1) \in \op{Ob}\left( \op{MF}_Z(Y, 0)\right)$, consider the coherent sheaf $B = \text{im}(\phi_0)$ and define the complex
\begin{align}\label{e:image}
    B \xrightarrow{i} E_1 \xrightarrow{\phi_1} E_0 \xrightarrow{q} B,
\end{align}
where $E_0$ is in degree 0.
Note that $i \circ q = \phi_0.$  We define a deformation of the folding of this complex by
\[
\begin{tikzcd}[ampersand replacement=\&]
E_1 \oplus B 
\arrow[r, swap, bend right, "\Psi_1 ={{\begin{pmatrix} 
\phi_1 & 0 \\ 0 & 0
\end{pmatrix}}}"] \& E_0 \oplus B \arrow[l, swap, bend right, "\Psi_0 ={{\begin{pmatrix} 
0 & i \\ q & -t \cdot 1
\end{pmatrix}}}"]
\end{tikzcd}
\]
where $t$ is a parameter and $1$ denotes the identity map on $B$.  One checks that $\Psi_1 \circ \Psi_0 = 0$ and $\Psi_0 \circ \Psi_1 = 0.$
This defines a two-periodic complex $\cc C = (C_0, C_1, \Psi_0, \Psi_1)$ of coherent sheaves on $Y \times \af^1$, where, if we denote by $\pi_1\colon Y \times \af^1 \to Y$ the projection onto the first factor, we have
$$C_1 = \pi_1^*(E_1 \oplus B), C_0 = \pi_1^*(E_0 \oplus B).$$
At $t = 0$, $\cc C|_{t=0}$ is the folding of \eqref{e:image}.  We claim that at $t\neq 0$, $\cc C|_{t}$ is isomorphic to the direct sum of $\cc E$ and a trivial factorization of $0$.  Consider the changes of coordinates:
\begin{align}
  M_1(t)\colon  E_1 \oplus B \xrightarrow{{\begin{pmatrix} 
1 & i/t \\ 0 & -1
\end{pmatrix}}} E_1 \oplus B
\end{align}
and 
\begin{align}
    M_0(t)\colon E_0 \oplus B \xrightarrow{{\begin{pmatrix} 
1 & 0 \\ -q/t & 1
\end{pmatrix}}} E_0 \oplus B.
\end{align}
I.e., replace the differentials $\Psi_0$ and $\Psi_1$ by  $$M_1(t) \Psi_0 M_0(t)^{-1} \text{ and }
M_0(t) \Psi_1 M_1(t)^{-1}.$$
In these coordinates, $\cc C|_{t}$ is given as
\begin{equation}\label{e:Ct}
\begin{tikzcd}[ampersand replacement=\&]
E_1 \oplus B 
\arrow[r, swap, bend right, "{{\begin{pmatrix} 
\phi_1 & 0 \\ 0 & 0
\end{pmatrix}}}"] \& E_0 \oplus B \arrow[l, swap, bend right, "{{\begin{pmatrix} 
\phi_0/t & 0 \\ 0 &  t
\end{pmatrix}}}"]
\end{tikzcd}
\end{equation}
which is isomorphic to $\cc E \oplus D(B)$, where $D(B)$ denotes the trivial factorization
\[
\begin{tikzcd}[ampersand replacement=\&]
 B 
\arrow[r, swap, bend right, "0"] \&  B \arrow[l, swap, bend right, "1"]
\end{tikzcd}.
\]

Next apply Lemma~\ref{l:resolve} to resolve $\cc C$ by a quasi-isomorphic two-periodic complex of locally free sheaves   $\cc T \to \cc C$. Following the procedure in the proof of the lemma, we obtain an exact sequence
\begin{align}
    \label{e:LES2}
0 \to \cc P^m \to \cdots \to \cc P^0 \to \cc C \to 0 \end{align}
in $Z^0\op{Fact}(Y\times \af^1, 0),$
and define $\cc T$ to be the totalization of $\cc P^m \to \cdots \to \cc P^0$.
The components of \eqref{e:LES2} are flat over $\af^1$, thus restricting to $t \in \af^1$ preserves exactness.  In particular, 
$$\cc T|_{t} \to \cc C|_{t}$$ is a quasi-isomorphism for all $t$. By \eqref{e:Ct} and Lemma~\ref{l:exactfibers}, $\cc T|_t$ is fiberwise exact off $Z$ for all $t \in [0,1].$

Let $\cc N$ be a resolution of $D(B).$
By items \eqref{j2} and \eqref{j3} of Lemma~\ref{l:resolve}, we have
$$\alpha^{\ZZ/2}_*(\cc T|_{t=1}) = \alpha^{\ZZ/2}_*(\cc E \oplus \cc N) = \alpha^{\ZZ/2}_*(\cc E) + \alpha^{\ZZ/2}_*(\cc N) = \alpha^{\ZZ/2}_*(\cc E).$$
Let $L_\bullet$ be a resolution of \eqref{e:image}.  Then $f(L_\bullet)$ is a resolution of $\cc C|_{t=0},$ thus 
$$\alpha^{\ZZ/2}_*(\cc T|_{t=0}) = \alpha^{\ZZ/2}_*(f(L_\bullet)).$$

Finally, letting $t$ vary from 0 to 1, we obtain a homotopy of complexes of topological vector bundles, exact off $Z$, from $\alpha^{\ZZ/2}_*(\cc T|_{t=0})$ to $\alpha^{\ZZ/2}_*(\cc T|_{t=1}),$ 
thus they are equal in $K^0_{\op{top}}(Y, Y\setminus Z).$

\end{proof}

\section{Hirzebruch--Riemann--Roch for matrix factorizations}
In this section we complete the proof of our main theorem.
\subsection{Multiplicativity of $\alpha^Z_{(Y, w)}$}
The tensor product of $G_\bullet \in \cc K^0_{Z}(Y, -w)$ and $F_\bullet \in \cc K^0_{Z}(Y, w) $ naturally lies in $\lim_{U \supset Z} K^0_{\op{top}}\left(U,  U \setminus  Z\right)$  which we may identify with $K^0_{\op{top}}\left(Y,  Y \setminus  Z\right)$ as in \eqref{e:exc}.
We have the following.
\begin{theorem}\label{t:locvtens}
There is a commuting diagram
\[
\begin{tikzcd}
K_0(\op{MF}(Y, -w)) \otimes K_0(\op{MF}(Y, w)) \ar[d, "\alpha_{(Y, -w)}^{Z} \otimes \alpha_{(Y, w)}^{Z}"] \ar[r, "-\otimes -"] & K_0(\op{MF}_Z(Y, 0)) \ar[d, "\alpha^{\ZZ/2}_*"] \\
\cc K^0_{Z}(Y, -w) \otimes \cc K^0_{Z}(Y, w) \ar[r, "-\otimes -"] & K^0_{\op{top}}(Y, Y\setminus Z).    
\end{tikzcd}
\]
\end{theorem}
\begin{proof}
    Given $\cc G \in \op{MF}(Y, -w)$ and $\cc F \in \op{MF}(Y, w),$ 
let $D^G = \phi^G_1 - (\phi^G_0)^*$ and $D^F = \phi^F_1 - (\phi^F_0)^* .$
    
We see that 
$\alpha_{(Y, -w)}^{Z}(\cc G) \otimes \alpha_{(Y, w)}^{Z}(\cc F)$
is a three-term complex $S_\bullet \in K^0_{\op{top}}(Y, Y \setminus Z)$ given by
\[
\begin{tikzcd}[ampersand replacement=\&]
G_1 \otimes F_1 
\arrow[r, swap, "{{\begin{pmatrix} 
-D^F \\ D^G
\end{pmatrix}}}"] \&  G_1 \otimes F_0 \oplus G_0 \otimes F_1  \ar[r, swap, "{{\begin{pmatrix} 
D^G
 & 
 D^F
\end{pmatrix}}}"]
\& G_0 \otimes F_0
\end{tikzcd}
\]
By scaling the first map by a path from 1 to $-1$ along the unit circle, 
we obtain a homotopy between $S_\bullet$
and
\begin{equation}
    \label{e:t1}
\begin{tikzcd}[ampersand replacement=\&]
G_1 \otimes F_1 
\arrow[r, swap, "{{\begin{pmatrix}  
D^F \\ -D^G
\end{pmatrix}}}"] \&  G_1 \otimes F_0 \oplus G_0 \otimes F_1  \ar[r, swap, "{{\begin{pmatrix} 
D^G
 & 
 D^F
\end{pmatrix}}}"]
\& G_0 \otimes F_0
\end{tikzcd}
\end{equation}

If one first takes the tensor product of matrix factorizations $\cc T = \cc G \otimes \cc F \in \op{Ob}\left( \op{MF}_Z(Y, 0)\right)$, then 
applies $\alpha^{\ZZ/2}_*,$
the associated two-term complex $T_\bullet \in K^0_{\op{top}}(Y, Y \setminus Z)$ is given by 
\begin{equation}
    \label{e:t2}
\begin{tikzcd}[ampersand replacement=\&]
G_1 \otimes F_0 \oplus G_0 \otimes F_1
\arrow[rrrr, swap, "{{\begin{pmatrix} 
D^G& D^F \\
(D^F)^* &  -(D^G)^* 
\end{pmatrix}}}"] \&  \& \& \&
  G_0 \otimes F_0 \oplus G_1 \otimes F_1
\end{tikzcd}.
\end{equation}

Using Atiyah's folding argument from \cite{Atiyah}, a complex 
$A \xrightarrow{f} B \xrightarrow{g} C$ is represented in relative $K$-theory by the two-term complex 
$$B \xrightarrow[{\begin{pmatrix} 
g\\
f^*
\end{pmatrix}}]{} C \oplus A.$$
From this one concludes that \eqref{e:t1} and \eqref{e:t2} represent the same class in $K^0_{\op{top}}(Y, Y \setminus Z).$
\end{proof}

\subsection{Proof of Hirzebruch--Riemann--Roch}

Recall that $p\colon Z \to pt$ denotes the projection to a point.  Consider the pushforward maps 
\begin{align*}
\RR p_*\colon &K^{\op{alg}}_*(Z) \to K^{\op{alg}}_*(pt) \\
    p_!\colon &K^{\op{top}}_*(Z) \to K^{\op{top}}_*(pt).
\end{align*} 
By \cite{BFMKtheory}, the following diagram commutes
\begin{equation}\label{e:BFM}
\begin{tikzcd}
    K^{\op{alg}}_0(Z) \ar[d, "\alpha_*"] \ar[r, "\RR p_*"] & K^{\op{alg}}_0(pt) \ar[d, "\alpha_*^{pt}"] \ar[d, swap, " \cong"] \\
    K^{\op{top}}_0(Z) \ar[r, "p_!"] & K^{\op{top}}_0(pt).
\end{tikzcd}
\end{equation}

\begin{theorem}\label{t:HRR1}  For matrix factorizations $\cc E, \cc F \in \op{Ob}\left(\op{MF}(Y, w)\right),$
we have
$$\chi^{\ZZ/2}(\cc E, \cc F) = \rk p_!h_{\op{top}}\left(\alpha_{(Y, -w)}^{Z}(\cc E^\vee) \otimes \alpha_{(Y, w)}^{Z}(\cc F)\right).$$
\end{theorem}

\begin{proof}
The ingredients of the proof have already been established.  What is left is to combine them.  By Proposition~\ref{p:chiZ2}, \begin{align*}
    \chi^{\ZZ/2}(\cc E, \cc F) &= \rk \RR p_*\left( h^{\ZZ/2}_{\op{alg}}(\cc E^\vee \otimes \cc F)\right) \\
    &= \rk \alpha_*^{pt} \RR p_*\left( h^{\ZZ/2}_{\op{alg}}(\cc E^\vee \otimes \cc F)\right).
\end{align*}
It then suffices to show that the following diagram commutes:
\begin{equation}\label{e:bigdiagram}
    \begin{tikzcd}
    K_0(\op{MF}(Y, -w)) \otimes  K_0(\op{MF}(Y, w)) \ar[d, "\alpha_{(Y, -w)}^{Z} \otimes \alpha_{(Y, w)}^{Z}"] \ar[r, " - \otimes -"] & K_0(\op{MF}_Z(Y, 0)) \ar[d, swap, "h_{\op{top}} \circ \alpha^{\ZZ/2}_*"]\ar[r, "h_{\op{alg}}^{\ZZ/2}"]  & 
    K_0^{\op{alg}}(Z) \ar[dl, "\alpha_*"] 
    \ar[d, "\alpha^{pt}_* \circ \RR p_*"]
    \\
    \cc K^0_{Z}(Y, -w) \otimes \cc K^0_{Z}(Y, w) \ar[r, "h_{\op{top}}( - \otimes -)"] & K_0^{\op{top}}( Z) \ar[r, "p_!"] &  K^{\op{top}}_{0}(pt)
    \end{tikzcd}
\end{equation}
The  left square commutes by Theorem~\ref{t:locvtens}.  The top right triangle commutes by  Proposition~\ref{p:commy}.  The commutativity of the lower right triangle is \eqref{e:BFM}.
\end{proof}
Applying Corollary~\ref{c:defvsloc}, we immediately obtain the following:
\begin{corollary}\label{c:chivschitop}
 \[  \chi^{\ZZ/2}(\cc E, \cc F) = 
 \chi^{\op{top}}\left( \alpha_{(Y, -w)}(\cc E^\vee), \alpha_{(Y, w)}(\cc F)\right).\]
\end{corollary}

Following \cite{BFM}, define $$\ch_*\colon K_0^{\op{top}}(Z) = K^0_{\op{top}}(\CC^n, \CC^n \setminus Z) \xrightarrow{\ch_{\op{loc}}} H^*(\CC^n, \CC^n \setminus Z; \QQ) \xrightarrow{[\CC^n] \cap -} H_*(Z; \QQ).$$ 
Alternatively,
for $Z$ a closed subset of a smooth complex variety $Y$, $\ch_*$ is   equal to the composition
$$K_0^{\op{top}}(Z) \xrightarrow{h_{\op{top}}^{-1}} K^0_{\op{top}}(Y, Y \setminus Z) \xrightarrow{\op{Td}_Y \cup \ch_{\op{loc}}}  H^*(Y, Y \setminus Z; \QQ) \xrightarrow{[Y] \cap -} H_*(Z; \QQ).$$ 
The map $\ch_*$ is covariant for proper maps \cite[Section~5]{BFMKtheory}.

\begin{corollary}\label{c:HRR2}
 \begin{equation} \label{e:HRR} \chi^{\ZZ/2}(\cc E, \cc F) = \int_Y \op{Td}_Y \ch_{(Y, -w)}(\cc E^\vee) \wt \cup \ch_{(Y, w)}(\cc F).\end{equation}
\end{corollary}
\begin{proof}

We compute
\begin{align*}
    \chi^{\ZZ/2}(\cc E, \cc F) &=
 \rk p_! h_{\op{top}} \left( \alpha_{(Y, -w)}(\cc E^\vee)\wt \otimes  \alpha_{(Y, w)}(\cc F)\right) \\
    &= p_* \ch_* h_{\op{top}} \left( \alpha_{(Y, -w)}(\cc E^\vee)\wt \otimes  \alpha_{(Y, w)}(\cc F)\right) \\
    &= \int_Y\op{Td}_Y \ch_{\op{loc}}\left( \alpha_{(Y, -w)}(\cc E^\vee)\wt \otimes  \alpha_{(Y, w)}(\cc F)\right)  
    \\
    &= \int_Y \op{Td}_Y \ch_{(Y, -w)}(\cc E^\vee) \wt \cup \ch_{(Y, w)}(\cc F).
\end{align*}
The first equality is Corollary~\ref{c:chivschitop}. The second is by the covariance of $\ch_*$ with respect to the pushforward via $p\colon Z \to pt$.  The third is the definition of $\ch_*$, and the fourth is by the  multiplicativity of the localized Chern character $\ch_{\op{loc}}$ \cite[(1.8)]{Ive}.

\end{proof}

\bibliographystyle{alpha}
\bibliography{references2}

@article {BFM,
    AUTHOR = {Baum, Paul and Fulton, William and MacPherson, Robert},
     TITLE = {Riemann-{R}och for singular varieties},
   JOURNAL = {Inst. Hautes \'Etudes Sci. Publ. Math.},
  FJOURNAL = {Institut des Hautes \'Etudes Scientifiques. Publications
              Math\'ematiques},
    NUMBER = {45},
      YEAR = {1975},
     PAGES = {101--145},
      ISSN = {0073-8301,1618-1913},
   MRCLASS = {14F05 (14C10)},
  MRNUMBER = {412190},
MRREVIEWER = {J.-P.\ Jouanolou},
       URL = {http://www.numdam.org/item?id=PMIHES_1975__45__101_0},
}

@article {BFMKtheory,
    AUTHOR = {Baum, Paul and Fulton, William and MacPherson, Robert},
     TITLE = {Riemann-{R}och and topological {$K$}\ theory for singular
              varieties},
   JOURNAL = {Acta Math.},
  FJOURNAL = {Acta Mathematica},
    VOLUME = {143},
      YEAR = {1979},
    NUMBER = {3-4},
     PAGES = {155--192},
      ISSN = {0001-5962,1871-2509},
   MRCLASS = {14F12 (14C40)},
  MRNUMBER = {549773},
MRREVIEWER = {Allen\ B.\ Altman},
       DOI = {10.1007/BF02392091},
       URL = {https://doi.org/10.1007/BF02392091},
}

@article {OrlNA,
    AUTHOR = {Orlov, Dmitri},
     TITLE = {Matrix factorizations for nonaffine {LG}-models},
   JOURNAL = {Math. Ann.},
  FJOURNAL = {Mathematische Annalen},
    VOLUME = {353},
      YEAR = {2012},
    NUMBER = {1},
     PAGES = {95--108},
      ISSN = {0025-5831,1432-1807},
   MRCLASS = {14F05 (18E30)},
  MRNUMBER = {2910782},
MRREVIEWER = {Pawel\ Sosna},
       DOI = {10.1007/s00208-011-0676-x},
       URL = {https://doi.org/10.1007/s00208-011-0676-x},
}

@article {Ive,
    AUTHOR = {Iversen, Birger},
     TITLE = {Local {C}hern classes},
   JOURNAL = {Ann. Sci. \'Ecole Norm. Sup. (4)},
  FJOURNAL = {Annales Scientifiques de l'\'Ecole Normale Sup\'erieure.
              Quatri\`eme S\'erie},
    VOLUME = {9},
      YEAR = {1976},
    NUMBER = {1},
     PAGES = {155--169},
      ISSN = {0012-9593},
   MRCLASS = {14F25 (14C15 55F40)},
  MRNUMBER = {460332},
MRREVIEWER = {S.\ L.\ Kleiman},
       URL = {http://www.numdam.org/item?id=ASENS_1976_4_9_1_155_0},
}

@article {Orlov,
    AUTHOR = {Orlov, D. O.},
     TITLE = {Triangulated categories of singularities and {D}-branes in
              {L}andau-{G}inzburg models},
   JOURNAL = {Tr. Mat. Inst. Steklova},
  FJOURNAL = {Trudy Matematicheskogo Instituta Imeni V. A. Steklova},
    VOLUME = {246},
      YEAR = {2004},
     PAGES = {240--262},
      ISSN = {0371-9685,3034-1809},
   MRCLASS = {81T40 (14E15 18E30 81T30)},
  MRNUMBER = {2101296},
}

@incollection{G2,
	Address = {Boston, MA},
	Author = {Givental, Alexander},
	Booktitle = {Topological field theory, primitive forms and related topics ({K}yoto, 1996)},
	Pages = {141--175},
	Publisher = {Birkh\"auser Boston},
	Series = {Progr. Math.},
	Title = {A mirror theorem for toric complete intersections},
	Volume = {160},
	Year = {1998}}

@book{Pos1,
  author    = {Positselski, Leonid},
  title     = {Two Kinds of Derived Categories, Koszul Duality, and Comodule-Contramodule Correspondence},
  series    = {Memoirs of the American Mathematical Society},
  volume    = {212},
  number    = {996},
  pages     = {vi+133},
  year      = {2011},
  publisher = {American Mathematical Society},
  address   = {Providence, RI},
  isbn      = {978-0-8218-5296-5},
  doi       = {10.1090/S0065-9266-2010-00631-8}
}

@article{Pos2,
  author    = {Efimov, Alexander I. and Positselski, Leonid},
  title     = {Coherent analogues of matrix factorizations and relative singularity categories},
  journal   = {Algebra \& Number Theory},
  volume    = {9},
  number    = {5},
  year      = {2015},
  pages     = {1159--1292},
  doi       = {10.2140/ant.2015.9.1159},
  eprint    = {1102.0261},
  archivePrefix = {arXiv},
  primaryClass  = {math.CT}
}

@unpublished{KimKim2023,
  author  = {Kim, Hoil and Kim, Taejung},
  title   = {Canonical Pairing and {H}irzebruch--{R}iemann--{R}och Formula for Matrix Factorizations},
   note = {arXiv:2304.11675},
  year    = {2023}
}

@article{KimHRR,
title = {Hirzebruch-{R}iemann-{R}och for global matrix factorizations},
journal = {Advances in Mathematics},
volume = {485},
pages = {109076},
year = {2026},
issn = {0001-8708},
doi = {https://doi.org/10.1016/j.aim.2023.109076},
url = {https://www.sciencedirect.com/science/article/pii/S0001870823002190},
author = {Bumsig Kim}
}

@article{CKS,
  title={Riemann–{R}och for stacky matrix factorizations},
  author={Dongwook Choa and Bumsig Kim and Bhamidi Sreedhar},
  journal={Forum of Mathematics, Sigma},
  year={2022},
  url={https://api.semanticscholar.org/CorpusID:246679881}
}

@article {BFKKer,
    AUTHOR = {Ballard, Matthew and Favero, David and Katzarkov, Ludmil},
     TITLE = {A category of kernels for equivariant factorizations and its
              implications for {H}odge theory},
   JOURNAL = {Publ. Math. Inst. Hautes \'Etudes Sci.},
  FJOURNAL = {Publications Math\'ematiques. Institut de Hautes \'Etudes
              Scientifiques},
    VOLUME = {120},
      YEAR = {2014},
     PAGES = {1--111},
      ISSN = {0073-8301,1618-1913},
   MRCLASS = {14F05 (14C30 18E30 18G55)},
  MRNUMBER = {3270588},
MRREVIEWER = {Pawel\ Sosna},
       DOI = {10.1007/s10240-013-0059-9},
       URL = {https://doi.org/10.1007/s10240-013-0059-9},
}

@article{Asp,
	Author = {Aspinwall, Paul S.},
	Day = {21},
	Doi = {10.1007/JHEP07(2015)104},
	Issn = {1029-8479},
	Journal = {Journal of High Energy Physics},
	Month = {Jul},
	Number = {7},
	Pages = {104},
	Title = {Exoflops in two dimensions},
	Url = {https://doi.org/10.1007/JHEP07(2015)104},
	Volume = {2015},
	Year = {2015}}

@article{Sha,
	Author = {Sharpe, Eric},
	Doi = {10.1016/j.geomphys.2013.08.012},
	Fjournal = {Journal of Geometry and Physics},
	Issn = {0393-0440},
	Journal = {J. Geom. Phys.},
	Mrclass = {81T75 (81T40)},
	Mrnumber = {3118585},
	Mrreviewer = {Si Li},
	Pages = {256--265},
	Title = {Predictions for {G}romov-{W}itten invariants of noncommutative resolutions},
	Url = {https://doi.org/10.1016/j.geomphys.2013.08.012},
	Volume = {74},
	Year = {2013}}

@unpublished{HV,
	Author = {Hori, Kentaro and Vafa, Cumrun},
	note = {arXiv:hep-th/0002222},
	Title = {{Mirror symmetry}},
	Year = {2000}}

@unpublished{ShoeTopChern, 
  author = {Mark Shoemaker},
  title  = {A topological {C}hern character for matrix factorizations},
  note   = {arXiv:2607.21788},
  month  = {July},
  year   = {2026}
}

@article {PVStacks,
    AUTHOR = {Polishchuk, Alexander and Vaintrob, Arkady},
     TITLE = {Matrix factorizations and singularity categories for stacks},
   JOURNAL = {Ann. Inst. Fourier (Grenoble)},
  FJOURNAL = {Universit\'e{} de Grenoble. Annales de l'Institut Fourier},
    VOLUME = {61},
      YEAR = {2011},
    NUMBER = {7},
     PAGES = {2609--2642},
      ISSN = {0373-0956,1777-5310},
   MRCLASS = {14A20 (14D21 14F05 18E30)},
  MRNUMBER = {3112502},
MRREVIEWER = {Frank\ Neumann},
       DOI = {10.5802/aif.2788},
       URL = {https://doi.org/10.5802/aif.2788},
}

@book {Atiyah,
    AUTHOR = {M. F. Atiyah},
     TITLE = {K-theory},
      NOTE = {Notes by D. W. Anderson},
 PUBLISHER = {Addison-Wesley Publishing Company Advanced Book Program, Redwood City, CA},
      YEAR = {1989},
}

@article{OhSr, title={LOCALIZATION BY $2$-PERIODIC COMPLEXES AND VIRTUAL STRUCTURE SHEAVES}, volume={21}, DOI={10.1017/S1474748020000626}, number={5}, journal={Journal of the Institute of Mathematics of Jussieu}, author={Oh, Jeongseok and Sreedhar, Bhamidi}, year={2022}, pages={1477–1506}}

@article{BW,
  author  = {Burke, Jesse and Walker, Mark E.},
  title   = {Matrix factorizations over projective schemes},
  journal = {Homology, Homotopy and Applications},
  volume  = {14},
  number  = {2},
  pages   = {37--61},
  year    = {2012}
}

@article {PVChern,
    AUTHOR = {Polishchuk, Alexander and Vaintrob, Arkady},
     TITLE = {Chern characters and {H}irzebruch-{R}iemann-{R}och formula for
              matrix factorizations},
   JOURNAL = {Duke Math. J.},
  FJOURNAL = {Duke Mathematical Journal},
    VOLUME = {161},
      YEAR = {2012},
    NUMBER = {10},
     PAGES = {1863--1926},
      ISSN = {0012-7094,1547-7398},
   MRCLASS = {14F05 (16E40 18G60)},
  MRNUMBER = {2954619},
MRREVIEWER = {David\ Favero},
       DOI = {10.1215/00127094-1645540},
       URL = {https://doi.org/10.1215/00127094-1645540},
}

@article {KiPo,
    AUTHOR = {Kim, Bumsig and Polishchuk, Alexander},
     TITLE = {Atiyah class and {C}hern character for global matrix
              factorisations},
   JOURNAL = {J. Inst. Math. Jussieu},
  FJOURNAL = {Journal of the Institute of Mathematics of Jussieu. JIMJ.
              Journal de l'Institut de Math\'ematiques de Jussieu},
    VOLUME = {21},
      YEAR = {2022},
    NUMBER = {4},
     PAGES = {1445--1470},
      ISSN = {1474-7480,1475-3030},
   MRCLASS = {14F08 (18G80)},
  MRNUMBER = {4454348},
MRREVIEWER = {Xuan\ Yu},
       DOI = {10.1017/S1474748020000614},
       URL = {https://doi.org/10.1017/S1474748020000614},
}

\end{document}